\documentclass[11pt,fleqn]{amsart}
\usepackage[utf8]{inputenc}
\usepackage[T1]{fontenc}
\usepackage[margin=1in]{geometry}

\usepackage[english]{babel}
\usepackage{needspace}
\usepackage{amsmath}
\usepackage{amssymb}
\usepackage{amsthm}
\usepackage{mathtools}
\usepackage{xcolor}

\usepackage{stmaryrd}
\usepackage{eucal}
\usepackage{comment}
\usepackage{hyperref}
\usepackage[shortlabels]{enumitem}
\setenumerate{itemsep=0.005ex}
\usepackage{needspace}
\usepackage{etoolbox} 

\AtBeginEnvironment{theorem}{\Needspace{5\baselineskip}}

\theoremstyle{plain}
\newtheorem*{theorem*}{Theorem}

\newtheorem{theorem}{Theorem}
\newtheorem{lemma}{Lemma}
\newtheorem{proposition}{Proposition}
\newtheorem{corollary}{Corollary}
\newtheorem{problem}{Problem}
\theoremstyle{definition}
\newtheorem*{definition}{Definition}

\theoremstyle{remark}
\newtheorem*{remark}{Remark}

\newcommand{\R}{{\mathbb{R}}}

\newcommand{\E}{\mathbb E}
\newcommand{\Prob}{\mathbb P}

\usepackage{mathrsfs}

\usepackage{nicefrac,xcolor,upref}

\allowdisplaybreaks

\addtocounter{footnote}{1}

\def\rmi{{\rm i}}        
\def\rme{{\rm e}}

\begin{document}

\title[Normal numbers to multiplicatively independent bases]{Normal numbers to multiplicatively independent bases\\ in Cantor sets of Hausdorff dimension zero}

\author{Verónica Becher}
\address{ICC Facultad de Ciencias Exactas y Naturales, Universidad de Buenos Aires \& CONICET, Pabell\'on 0, Ciudad Universitaria, 1428, Buenos Aires, Argentina}
\email{vbecher@dc.uba.ar}

\author{Yann Bugeaud}
\address{I.R.M.A., UMR 7501, Universit\'e de Strasbourg
et CNRS, 7 rue Ren\'e Descartes, 67084 Strasbourg Cedex, France}
\email{bugeaud@math.unistra.fr}

\author{Simón Lew Deveali}
\address{ICC, Facultad de Ciencias Exactas y Naturales, Universidad de Buenos Aires \& CONICET, Pabell\'on 0, Ciudad Universitaria, 1428, Buenos Aires, Argentina}
\email{sdeveali@dc.uba.ar}

\begin{abstract}
For any given integer $b \ge 2$, we show
that there exist uncountably many real numbers whose base-$b$ entropy is $0$ and that are 
normal to every integer base multiplicatively independent of~$b$. 
Furthermore, we establish that there are uncountably many Liouville numbers in the middle-third Cantor set that are normal to
every integer base $r \ge 2$ not divisible by $3$ and are not normal to any integer base
divisible by~$3$. 
\end{abstract}

\subjclass[2020]{11K16; 11A63, 11L07}
\keywords{Normal numbers, Digital problems, Estimates on exponential sums}

\maketitle

\tableofcontents

\section{Introduction and Statement of Results}\label{sec:introduction}

Throughout this paper, $\lfloor x \rfloor$ denotes the greatest
integer less than or equal to $x$ and $\lceil x \rceil$
denotes the smallest integer greater than or equal to $x$.
Let $b \ge 2$ be an integer.
For a non-zero real number $\xi$, write
$$
\xi = \lfloor \xi \rfloor + \sum_{k \ge 1} \, {\omega_k \over b^k} =     
\lfloor \xi \rfloor + 0.\omega_1 \omega_2 \ldots ,
$$
where each digit $\omega_k$ is an integer from $\{0, 1, \ldots , b-1\}$ and
an infinity of the $\omega_k$ are not equal to~$b-1$.
The sequence $(\omega_k)_{k \ge 1}$ is uniquely determined by
the fractional part of $\xi$.
With a slight abuse of notation, we call it 
the base-$b$ expansion of~$\xi$.

We begin by introducing several notions which 
are commonly used to
measure the complexity of the base-$b$ expansion of  a real number.
For a positive integer $n$, let 
$p(n, \xi, b)$ denote the total number of distinct blocks of $n$ digits
in the base-$b$  expansion of $\xi$, that is,
$$
p(n, \xi, b) = {\rm Card} \{(\omega_{j+1}, \ldots , \omega_{j+n}) : j \ge 0\}. 
$$
Obviously,  we have
$
1 \le p(n, \xi, b) \le b^n,
$
and both inequalities are sharp.
If $\xi$ is rational, then its base-$b$ expansion is
ultimately periodic, thus, the
numbers $p(n, \xi, b)$, $n \ge 1$, 
are uniformly bounded by a constant depending only 
on $\xi$ and $b$. 
If $\xi$ is irrational, then, 
by a classical result of Morse and Hedlund~\cite{MoHe38,MoHe40},
we know that $p(n, \xi, b)\ge n+1$ for
every positive integer $n$, and these inequalities are sharp.     
Furthermore, since 
\begin{equation}   \label{submult}
p(n + n', \xi, b) \le p(n, \xi, b) \cdot p(n', \xi, b)   
\end{equation}
holds for every positive integers $n, n'$,
the sequence $(\log p(n, \xi, b))_{n \ge 1}$
is sub-additive, thus the sequence
$((\log p(n, \xi, b))/n)_{n \ge 1}$ converges.

\begin{definition}
Let $b \ge 2$ be an integer and $\xi$ a real number. 
The entropy of $\xi$ in base $b$, denoted by $E(\xi, b)$, is
defined by
$$
E(\xi, b) =  \lim_{n \to + \infty} \, 
{\log_b p(n, \xi, b) \over n}.
$$
\end{definition}

This definition differs by a factor $(\log b)$ from that given in 
\cite[Definition 4.18]{BuLiv2}. Furstenberg \cite[Proposition III.1]{Fur67} showed that $E(\xi, b)$ is 
equal to the Hausdorff dimension of the closure of the set $(\{b^n \xi \})_{n \ge 1}$, where
$\{ \cdot \}$ denotes the fractional part. 

It follows from~\eqref{submult} that $E(\xi, b) = 1$ if, and only if,
$p(n, \xi, b) = b^n$ for every $n \ge 1$. 
Observe that the base-$b$ entropy of a real number  belongs to $[0, 1]$. 
Furthermore, the set of real numbers~$\xi$ having zero entropy in
some base $b \ge 2$ has zero Hausdorff dimension; see e.g.~\cite{MaMo12}.

Among the numbers with maximal entropy in base $b$, we have the 
real numbers in which base-$b$ expansion, for every $k \ge 1$, every finite block of 
$k$ digits occurs with the frequency $1/b^k$. 
Such numbers are called normal to base $b$. 

In `The new Scottish book' (Problem 144), 
Steinhaus~\cite{Stei58} asked whether normality with respect to infinitely many 
bases implies normality with respect to all other bases.
Negative answers have been given independently by Cassels~\cite{Cas59}
and W. M. Schmidt~\cite{Schm60}. We quote below the main result 
of~\cite{Schm62}; see also~\cite{BeBuSl16}.

\begin{theorem*}[Schmidt]
Let ${\mathcal R} \cup {\mathcal S}$ be a partition of the set of integers
greater than or equal to $2$ into two classes such that any two 
multiplicatively dependent integers fall in the same class.
The set of real numbers which are normal to every base
from ${\mathcal R}$ but not normal to every base from ${\mathcal S}$ is uncountable.
\end{theorem*}

All this motivates the following open questions.

\begin{problem}   \label{Pb1} 
Let ${\mathcal R} \cup {\mathcal S}$ be a partition of the set of integers
greater than or equal to $2$ into two classes such that any two 
multiplicatively dependent integers fall in the same class.
Are there uncountably many  real numbers which have entropy $1$ in every base
from ${\mathcal R}$ and entropy less than $1$ in every base from~${\mathcal S}$?
\end{problem}

\begin{problem}   \label{Pb2} 
Let ${\mathcal R} \cup {\mathcal S}$ be a partition of the set of integers
greater than or equal to $2$ into two classes such that any two 
multiplicatively dependent integers fall in the same class.
Are there uncountably many  real numbers which are normal to every base
from ${\mathcal R}$ and   have   entropy less than $1$ in every base from~${\mathcal S}$?
\end{problem}

Akhunzhanov~\cite{Akh02,Akh04} has made the first contribution towards Problem \ref{Pb1}. When ${\mathcal R}$ is the emptyset, 
he established the existence of uncountably many  real numbers which have entropy less than $1$
in every base. Actually, one can 
impose furthermore that these numbers have arbitrarily small, but positive, entropy in a given base; see~\cite{Bu12} and~\cite[Section 7.5]{BuLiv2}.  
This is, in some sense, the best one can hope. 
Indeed, a deep conjecture of Furstenberg~\cite{Fur70} asserts that, for every irrational 
real number $\xi$ and every multiplicatively independent integers $r$ and $s$, the 
sum of the Hausdorff dimensions of the closures of the sets $(\{r^n \xi \})_{n \ge 1}$
and $(\{s^n \xi \})_{n \ge 1}$ is at least equal to $1$; equivalently, 
we have $E(\xi, r) + E(\xi, s) \ge 1$. Thus, it is expected that no irrational real numbers 
have small entropy in two multiplicatively independent bases.

When the set~${\mathcal S}$ is of the form $\{b^n : n \ge 1\}$, 
for an integer $b$ that is not a power of an  integer, 
Hochman~\cite{Ho26} has recently solved (a strong form of) Problem \ref{Pb1} as follows. 

\begin{theorem*}[Hochman]
Let $b \ge 2$ be an integer. 
There exist uncountably many real numbers $\xi$ with minimal complexity in base~$b$  
and maximal complexity in every base multiplicatively independent of $b$, that is, with
$$
p(n, \xi, b) = n+1, \quad p(n, \xi, s) = s^n, \quad \hbox{for $n \ge 1$ and $s \ge 2$ with $\log_b s$ irrational}. 
$$
\end{theorem*}

In the present paper, we solve Problem~\ref{Pb2} 
when the set~${\mathcal S}$ is of the form $\{b^n : n \ge 1\}$, 
for an integer $b$ that is not a power of an  integer. 

\begin{theorem}\label{thm:main}
Let $b \ge 2$ be an integer. 
There exist uncountably many real numbers whose base-$b$ entropy is $0$ and that are 
normal to every integer base multiplicatively independent of~$b$. 
\end{theorem}

The real numbers in Theorem~\ref{thm:main} are obtained as follows.
We define explicitly a set $S$ of positive integers of density zero and we consider the real numbers
whose base-$b$ expansion has an arbitrary digit at the positions in $S$ and the digit $0$
at all other positions. There is a constant $c > 1$, depending only on $b$, such that each of
these numbers $\xi$ satisfies
$$
p(n, \xi, b) \le b^{c \, n \, (\log \log n) / (\log n)}, \quad n \ge \rme^\rme.  
$$  
We show that almost all of them, with respect to the uniform
measure on the digits at the positions in $S$, are normal to every integer base
multiplicatively independent of~$b$.

Let $b \ge 2$ be an integer. For a set $S$ of positive integers and integers $q \ge 1$ and $a \ge 0$, let
$$
P_q(a) = \{ w \in \{1, \ldots, q\} : a + w \in S \} .
$$

\begin{definition}
A set $S$ of positive integers is \emph{sparse for base $b$} if it has density zero and,
for every sufficiently large integer $q$,
\begin{itemize}
\item[(H1)] $P_q(a)$ has at least $30 \log q$ elements for every integer $a$ with $0 \le a \le b^{2q}$;
\item[(H2)] the sets $P_q(a)$, $0 \le a \le b^{2q}$, take at most $q^{3/2}$ distinct values.
\end{itemize}
For a set $S$ that is sparse for base $b$, we write $q_S$ for an integer such that
(H1) and (H2) hold for every~$q \ge q_S$.
\end{definition}

Let $S$ be a set of positive integers. Let ${\mathcal C}(S)$ be the set of real numbers whose
base-$b$ expansion has an arbitrary digit at the positions in $S$ and digit $0$ at all other positions, that is, 
$$
{\mathcal C}(S) = \Bigl\{ \sum_{k \in S} \omega_k b^{-k} : \omega_k \in \{0, \ldots, b - 1\} \Bigr\} ,
$$
and let $\eta$ be the probability measure on ${\mathcal C}(S)$ which is the distribution of
$\sum_{k \in S} \omega_k b^{-k}$ when the digits $\omega_k$, $k \in S$, are independent and each takes
the values $0, \ldots, b - 1$ with uniform  
probability~$1/b$.

\begin{theorem}\label{thm:normal}
Let $b \ge 2$ be an integer and   let $S$ be a set of positive integers that is sparse for base~$b$.
Then $\eta$-almost every number in ${\mathcal C}(S)$ is normal to  every integer base $r \ge 2$
multiplicatively independent of $b$.  In particular, ${\mathcal C}(S)$ contains uncountably many
such numbers.
\end{theorem}

 Theorem~\ref{thm:main} follows from Theorem~\ref{thm:normal} 
applied to an explicit sparse set.   

\begin{remark}  
Let $S$ be a set of positive integers  that is sparse for base $b$.
The set  ${\mathcal C}(S)$ has Hausdorff dimension zero. 
Indeed, for every $n \ge 1$,
fixing the digits at the positions in $S \cap \{1, \ldots, n\}$ shows that ${\mathcal C}(S)$
is  covered by $b^{|S \cap \{1, \ldots, n\}|}$ intervals of length $b^{-n}$, and, 
since $S$ has density zero, for every $s > 0$ the quantity
 $b^{|S \cap \{1, \ldots, n\}| - s n}$ tends to $0$ as $n$ tends to infinity.
The Fourier transform of $\eta$,
$$
\widehat{\eta}(t) = \int \rme^{2 \pi \rmi t x} \, d\eta(x)
= \prod_{k \in S} \frac{1}{b} \sum_{d= 0}^{b-1} \rme^{2 \pi \rmi t d b^{-k}} ,  
\quad t \in \R \, ,  
$$
does not tend to $0$ as $|t|$ tends to infinity. To see this, let $j \ge 1$ and $g \ge 2$ be
integers such that none of $j+1, \ldots, j+g-1$ is in $S$. For $t = b^j$ the factors with
$k \le j$ are equal to $1$, and the factor with $k = j + \ell$, where $\ell \ge g$, has modulus
$$
\frac{\sin (\pi b^{1-\ell})}{b \sin (\pi b^{-\ell})} \ge 1 - \frac{\pi^2}{6} \, b^{2-2\ell} ,
$$
because $u - u^3/6 \le \sin u \le u$ for $u \ge 0$. Hence
$$
|\widehat{\eta}(b^j)| \ge \prod_{\ell \ge g} \Bigl( 1 - \frac{\pi^2}{6} \, b^{2-2\ell} \Bigr)
\ge 1 - \frac{\pi^2}{6} \sum_{\ell \ge g} b^{2-2\ell} \ge 1 - 3 \, b^{2-2g} .
$$
Since $S$ has density zero, for every $g$ there are infinitely many such $j$, and therefore\linebreak
$\limsup_{j \to \infty} | \widehat{\eta}(b^j) | = 1/4$.   
Thus, Theorem~\ref{thm:normal} gives normality for almost every point of the support  
of a measure that is not a Rajchman measure and is supported on a set of Hausdorff dimension zero.
\end{remark}

A first partial result towards Theorem \ref{thm:main} 
was established by the first and third authors: in~\cite[Theorem 1]{BeLew26} asserts that there are  uncountably many real numbers 
whose base-$2$ entropy is $0$ and that are 
normal to every odd integer base. 
The techniques of that proof extend without any difficulties to show,
for any given $b \ge 2$, the existence of uncountably many real numbers 
whose base-$b$ entropy is $0$ and that are 
normal to every integer base $r$ coprime to $b$. 
When $r$ and $b$ have a common prime factor, additional obstacles appear.
As is classical in proofs of normality, we ultimately apply a theorem of Davenport,
Erd\H{o}s and LeVeque~\cite{DaErLe63}, and we have to bound from above exponential sums
whose terms have the form $\rme^{2 \pi \rmi \ell r^n / b^k}$, where $\ell, k, n$ are integers.
In the extreme case where $b$ divides an integer power of $r$, the integer $b^k$ divides
$r^n$ for every sufficiently large $n$; then each such term equals $1$ and only the trivial
estimate is available. To overcome this difficulty we need a careful arithmetical study
of the largest power of $b$ dividing integers of the form $\ell r^n$; this is done in
Subsection~\ref{Arbbase}.
In the end, we require a definition of sparse set much more restrictive than the one
in~\cite{BeLew26}: in Condition~(H1) the range of values of $a$ is exponential in $q$
instead of polynomial in $q$, and Condition~(H2) is new.

\begin{remark}   
For every computable set $S$ of positive integers that is sparse for base~$b$,
the algorithm in~\cite{BeLew26}, with the bounds of Lemma~\ref{lem:L2} in place of
those used there, produces a computable real number in ${\mathcal C}(S)$
that is normal to every integer base multiplicatively independent of~$b$.
\end{remark}
\medskip

Our last results are motivated by \cite[Problem 10.37]{BuLiv2}.  
A real number $\xi$ is a \emph{Liouville number} if it is irrational and, for every integer
$m \ge 1$, there are integers $p$ and $q \ge 2$ such that $|\xi - p/q| < q^{-m}$.     
The \emph{middle-third Cantor set} is the set ${\mathcal K}$ of real numbers in $[0, 1]$ that have a base-$3$
expansion with digits $0$ and $2$ only.
Clearly, no number in the middle-third Cantor set is normal to base $3$, nor to any power of $3$.    

For any increasing sequence $(u_n)_{n\ge 1}$ of positive integers such that 
$\limsup_{n \to + \infty} u_{n+1}/u_n = + \infty$, the real number $\sum_{n \ge 1} 3^{-u_n}$ a Liouville number 
in the middle-third Cantor set ${\mathcal K}$. 
Furthermore, by \cite{Cas59,Schm60}, the set ${\mathcal K}$ contains numbers that are normal to base $2$ and, by \cite{Bu02},  
there are Liouville numbers which are normal to base $2$. 
However, we do not know whether there 
are real numbers with all these three properties.   

\begin{problem}[{\cite[Problem 10.37]{BuLiv2}}]\label{Pb:liouville}
Prove that the middle third Cantor set contains Liouville numbers 
which are normal to base $2$. 
\end{problem}

The methods developed for the proofs of Theorem \ref{thm:normal} 
allow us to give a positive answer  
to a slightly more general question.   
We need to introduce some additional notation and to replace   
Conditions (H1) and (H2) by different assumptions.

Let $b \ge 2$ be an integer and let $S$ be a set of positive integers.
In this section we write ${\mathcal C}(b, S)$ for the set ${\mathcal C}(S)$ of the Introduction,
to make the base explicit,
$$
{\mathcal C}(b, S) = \Bigl\{ \sum_{k \in S} \omega_k b^{-k} : \omega_k \in \{0, \ldots, b - 1\} \Bigr\} ,
$$
and $\eta$ is, as before, the distribution of $\sum_{k \in S} \omega_k b^{-k}$ when the digits
$\omega_k$, $k \in S$, are independent and uniformly distributed on $\{0, \ldots, b-1\}$.
We consider the following two conditions on $S$:
\begin{itemize}
\item[(L1)] for every sufficiently large integer $q$, the set $P_q(a)$ has at least
$30 \log q$ elements for every integer $a$ with $0 \le a \le 15 \log q$;

\item[(L2)] for every integer $u \ge 2$  
there are integers $a \ge 1$ and $q \ge u a$ such that $P_q(a)$ is empty.    

\end{itemize}
Condition (L1) is Condition~(H1) of the definition of sparse for base $b$, restricted to
$0 \le a \le 15 \log q$. It holds, in particular, when $S \cap [1, q]$ has at least $45 \log q$
elements for every sufficiently large $q$, because $P_q(a)$ contains $k - a$ for each
$k \in S$ with $a < k \le q$.
The set $P_q(a)$ is empty exactly when $S$ has no element in the interval $(a, a + q]$.
So Condition (L2) says that $S$ has arbitrarily long gaps, long in proportion
 to where they start:
for every integer $u \ge 1$ there is an integer $a \ge 1$
 such that $S$ has no element in the
interval $(a, (u + 1) a]$.
A set $S$ that satisfies (L1) and (L2) does not satisfy Condition~(H1), 
so it is not sparse for base $b$ in the sense defined in Section~\ref{sec:introduction}.
Indeed, $S$ is infinite by (L1), so the integers $a$ given by (L2) 
for $u = 2, 3, \ldots$ are unbounded,    
and for each of them $S$ has no element in $(a, 2a]$.
For each such $a$, the integer $q = \lceil (\log_b a)/2 \rceil$ satisfies $a \le b^{2q}$ and
$q \le a$, so $P_q(a)$ is empty, and $q$ is arbitrarily large.

If $S$ satisfies (L2),  the set ${\mathcal C}(b, S)$  has Hausdorff dimension zero.
Indeed,  for every $n \ge 1$, fixing the digits at the positions
 in $S \cap [1, n]$  covers ${\mathcal C}(b, S)$
by $b^{|S \cap [1, n]|}$ intervals of length $b^{-n}$.
Let $s > 0$ and let $u$  be such that $1/(u+1) < s$. 
If $a$ is given by (L2) for  an integer $u' \ge u$ and
$n = (u'+1) a$, then $|S \cap [1, n]| \le a \le n / (u+1)$,
 so the $s$-dimensional sum of this  covering is at most
$b^{(1/(u+1) - s) n}$.
When $S$ is infinite, these $n$ are arbitrarily large, 
so the $s$-dimensional Hausdorff measure of
${\mathcal C}(b, S)$ is zero; when $S$ is finite, 
${\mathcal C}(b, S)$ is finite.

\begin{theorem}\label{thm:liouville}
Let $b \ge 2$ be an integer and let $S$ be a set of positive integers that satisfies
(L1) and~(L2).
Then $\eta$-almost every number in ${\mathcal C}(b, S)$ 
is a Liouville number that is normal to
every integer base $r \ge 2$ such that some prime factor of 
$b$ does not divide $r$,
and is not normal to any other integer base.
\end{theorem}

The Liouville numbers constructed in the proof of Theorem~\ref{thm:liouville}    
have the property that, for every integer  
$m \ge 1$, there are integers $p$ and $\ell \ge 2$ such that $|\xi - p/ b^\ell| < b^{-\ell m}$.
By Proposition~\ref{prop:notnormal}, such real numbers cannot be normal to   
an integer base $r \ge 2$ when every prime factor of $b$ also divides $r$.

When $b = 3$, the numbers in ${\mathcal C}(3, S)$ use the three digits $0$, $1$ and $2$, so
Theorem~\ref{thm:liouville} does not give numbers in the middle-third Cantor set.
For this we restrict the digits to $0$ and $2$.
Let $S$ be a set of positive integers. Let ${\mathcal K}(S)$ be the set of real numbers whose
base-$3$ expansion has the digit $0$ or $2$ at the positions in $S$ and the digit $0$
at all other positions,
$$
{\mathcal K}(S) = \Bigl\{ \sum_{k \in S} \omega_k 3^{-k} : \omega_k \in \{0, 2\} \Bigr\} ,
$$
and let $\gamma$ be the distribution of $\sum_{k \in S} \omega_k 3^{-k}$ when the digits
$\omega_k$, $k \in S$, are independent and each takes the values $0$ and $2$ with probability $1/2$.
The set ${\mathcal K}(S)$ is equal to the intersection of ${\mathcal C}(3, S)$  
with the middle-third Cantor set ${\mathcal K}$.  
We consider the following condition on $S$:
\begin{itemize}
\item[(L1')] for every sufficiently large integer $q$, the set $P_q(a)$ has at least
$75 \log q$ elements for every integer $a$ with $0 \le a \le 15 \log q$.
\end{itemize}
It holds, in particular, when $S \cap [1, q]$ has at least $90 \log q$
elements for every sufficiently large $q$.
Condition (L1') implies (L1). So a set $S$ that satisfies (L1') and (L2) 
does not satisfy Condition~(H1)
for $b = 3$, and ${\mathcal K}(S)$, 
which is contained in ${\mathcal C}(3, S)$, has Hausdorff dimension zero.

\begin{theorem}\label{thm:cantorae}
Let $S$ be a set of positive integers that satisfies (L1') and (L2).
Then $\gamma$-almost every number in ${\mathcal K}(S)$ is a Liouville number that is normal to
every integer base $r \ge 2$ not divisible by $3$ and is not normal to any integer base divisible by~$3$.
\end{theorem}

Applying Theorem~\ref{thm:cantorae} to an explicit set $S$ 
we obtain a positive answer to Problem~\ref{Pb:liouville}.

\begin{corollary}\label{cor:cantor}
There are uncountably many Liouville numbers in the middle-third Cantor set that are normal to
every integer base $r \ge 2$ not divisible by $3$ and are not normal to any integer base
divisible by~$3$.
\end{corollary}

During the preparation of this paper, we found      
a short research note that was posted on X 
by @slimer48484 on the 24th of November 2026 
and answers Problem~\ref{Pb:liouville} with a different and shorter argument.

\section{Proof of Theorem~\ref{thm:normal}}
\subsection{Arbitrary base} \label{Arbbase}

Throughout this section, $b \ge 2$ and $r \ge 2$ are multiplicatively independent integers
and $\ell$ is a positive integer; they are fixed until Section~\ref{sec:normal}, where $\ell$ varies.
For every $n \ge 0$ write
$$
\ell r^n = b^{a_n} u_n ,
$$
where $b^{a_n}$ is the largest power of $b$ dividing $\ell r^n$.

Let us first estimate $a_n$ in terms of $n$.
Write $\nu_b(x)$ for the   exponent of the largest power of $b$ dividing the positive integer $x$. Write
$$
b = p_1^{e_1} \cdots p_h^{e_h}, \quad r = p_1^{f_1} \cdots p_h^{f_h},
$$
where $p_1, \ldots, p_h$ are   distinct primes, $\max\{ e_i, f_i \} \ge 1$, for $i = 1, \ldots , h$, and
$$
\mu :=  \frac{f_1}{e_1} \le \ldots \le  \frac{f_h}{e_h},
$$
with the convention that $f_i / e_i = + \infty$ if $e_i = 0$;
  in particular $e_1 \ge 1$.
Observe that $b^{f_1}$ divides  $r^{e_1}$, while $b^{f_1+1}$ does   not.
In short, we have $\nu_b(r^{e_1}) = f_1$. 
Also, $r^{e_1} \not= b^{f_1}$ since  $b$ and $r$
are multiplicatively independent. By   performing the
Euclidean division of $n$ by $e_1$ we  get that
$$
\nu_b(r^n) = \mu n + O(1),
$$
where, as below, the constant
implicit in $O(1)$ depends only on  $b$ and $r$.
When $\mu = 0$, the techniques developed in~\cite{BeLew26} are sufficient.    
The case $\mu > 0$ brings additional difficulties.

\bigskip

Write $\ell = \ell' b^{\nu_b(\ell)}$, so that $b$ does not divide $\ell'$.
In particular $a_0 = \nu_b(\ell)$ and $u_0 = \ell'$.
We want to bound from above, for integers $q \ge 1$ and $m \ge 0$, the
number of $n < b^q$ such that $u_n \equiv u_m$ modulo~$b^q$.
Let $h_0$ be the number of indices $i$   with $f_i/e_i = \mu$, so  that $f_i/e_i = \mu$
for $i \le h_0$ and $f_i/e_i > \mu$ for $i > h_0$, and  put
$$
b_0 = p_1^{e_1} \cdots p_{h_0}^{e_{h_0}}, \qquad
b_1 = \frac{b}{b_0} = p_{h_0+1}^{e_{h_0+1}} \cdots p_h^{e_h} .
$$
Thus $b_1 = 1$ exactly when    every prime dividing $b$ divides $r$ in the same ratio;
this is the case  when $\gcd(b, r) = 1$ and when $b$   is a prime power.
For $b = 6$ and $r = 10$, one has $\mu = 0$, $b_0 = 3$  and $b_1 = 2$. 
For $b = 2$ and $r$ odd, one has $\mu = 0$, $b_0 = 2$  and $b_1 = 1$.   
The cases where $\mu > 0$ and $b_1 \ge 2$ yield several new difficulties, in    
comparison to~\cite{BeLew26}.  

Since $b^v$ divides $x$ if and only if $p_i^{e_i v}$ divides $x$ for every $i$,
\begin{equation}\label{eq:nub}
\nu_b(x) = \min_{e_i \ge 1} \Bigl\lfloor \frac{\nu_{p_i}(x)}{e_i} \Bigr\rfloor ,
\end{equation}
where the minimum is over the
 indices $i$ with $e_i \ge 1$.
More precisely than above, 
$\nu_b(r^n) = \lfloor \mu n \rfloor$,
 the minimum being attained at $i = 1$.

We keep this notation in the whole section. The primes $p_i$, the exponents $e_i$ and $f_i$, and
the numbers $\mu$, $h_0$, $b_0$ and $b_1$ depend only on $b$ and $r$.
The numbers $\ell'$, $a_n$ and $u_n$ depend also on $\ell$, and so does the number $\Delta$
defined in Lemma~\ref{lem:residue}.

\begin{lemma}\label{lem:val}
\begin{enumerate}[(i)]
\item For every $n \ge 0$,
$$
a_n \le \nu_b(\ell) + {\nu_{p_1}(\ell')}/{e_1} + \mu n .
$$
\item For $i \le h_0$ and $0 \le t < e_1$, 
$$\nu_{p_i}(u_t) \le \nu_{p_i}(\ell') + e_i - 1.
$$

\item For $i > h_0$ and $n \ge 0$, 
$\nu_{p_i}(u_n) \ge (n - e_i \nu_{p_1}(\ell'))/e_1$.
Then, for every $q \ge 1$, $b_1^q$ divides $u_n$   for every 
$$
n \ge e_1 \, (q + \nu_{p_1}(\ell')) \max_{1 \le j \le h} e_j .      
$$
\end{enumerate}
\end{lemma}

\begin{proof}
(i) Since $\ell r^n = b^{\nu_b(\ell)} \ell' r^n$, 
we have $a_n = \nu_b(\ell) + \nu_b(\ell' r^n)$,
 and  by~\eqref{eq:nub}
$$
\nu_b(\ell' r^n) \le \Bigl\lfloor \frac{\nu_{p_1}(\ell') + f_1 n}{e_1} \Bigr\rfloor
\le \frac{\nu_{p_1}(\ell')}{e_1} + \mu n .
$$
(ii) We have 
$a_t \ge \nu_b(\ell) + \nu_b(r^t) = \nu_b(\ell) + \lfloor \mu t \rfloor$. 
For $i \le h_0$ we have $f_i = e_i \mu$,  hence
$$
\nu_{p_i}(u_t) = \nu_{p_i}(\ell) + f_i t - e_i a_t
\le \nu_{p_i}(\ell) - e_i \nu_b(\ell) + e_i (\mu t - \lfloor \mu t \rfloor)
< \nu_{p_i}(\ell') + e_i .
$$
(iii) For $i > h_0$, by (i),
\begin{align*}
\nu_{p_i}(u_n) &= \nu_{p_i}(\ell') +   e_i \nu_b(\ell) + f_i n - e_i a_n
\\&\ge f_i n - e_i \mu n - \frac{e_i \nu_{p_1}(\ell')}{e_1} 
= \frac{(e_1 f_i -   e_i f_1) n -   e_i \nu_{p_1}(\ell')}{e_1}
\\&\ge \frac{n - e_i \nu_{p_1}(\ell')}{e_1} ,
\end{align*}
because $e_1 f_i - e_i f_1$ is a positive integer. 
If $n \ge e_1 (q + \nu_{p_1}(\ell'))  \max_j e_j$, 
then for every $i > h_0$,
$$
\frac{n - e_i \nu_{p_1}(\ell')}{e_1} \ge e_i (q + \nu_{p_1}(\ell')) 
- \frac{e_i \nu_{p_1}(\ell')}{e_1} \ge e_i q ,
$$
so $p_i^{e_i q}$ divides $u_n$, and $b_1^q$ divides $u_n$.
\end{proof}

When $b_1 = 1$ the value of $a_n$ is known exactly:
$$
a_n = \Bigl\lfloor \mu n + \min_{e_i \ge 1} \frac{\nu_{p_i}(\ell)}{e_i} \Bigr\rfloor .
$$
Indeed, in that case $\nu_{p_i}(\ell r^n)/e_i = \nu_{p_i}(\ell)/e_i + \mu n$
for every $i$ with $e_i \ge 1$, and the minimum of the integer parts in~\eqref{eq:nub} is the
integer part of the minimum.

\begin{lemma}\label{lem:lte}
Let   $p$ be a prime and $x \ge 2$ an integer   not divisible by $p$. 
Put $\lambda = \nu_p(x^{p-1} - 1)$ if $p$ is   odd and 
$\lambda = \nu_2(x^2 - 1) - 1$ if $p = 2$.
Then, for every integer $j \ge 1$,
$$
\nu_p(x^j - 1) \le \lambda + \nu_p(j) .
$$
\end{lemma}
\begin{proof}
Let $y\ge 2$ be an integer. 
If $p$ is odd and $p$ divides $y - 1$, then
$
\nu_p(y^s - 1) = \nu_p(y - 1) + \nu_p(s),$ for $s \ge 1$.    
If $y$ is odd and $s$ is even, then
$
\nu_2(y^s - 1) = \nu_2(y^2 - 1) + \nu_2(s) - 1 .
$
Let $p$ be odd and let $g$ be the order of $x$ modulo~$p$. If $g$ does not divide $j$,
then $p$ does not divide $x^j - 1$ 
and there is nothing to prove. If $g$ divides $j$, then
$$
\nu_p(x^j - 1) = \nu_p(x^g - 1) + \nu_p(j/g) = \nu_p(x^g - 1) + \nu_p(j),
$$
because $g$ divides $p - 1$. 
Taking $j = p - 1$ gives 
$\nu_p(x^g - 1) = \nu_p(x^{p-1} - 1) = \lambda$.

Let $p = 2$, so $x$ is odd.   If $j$ is odd, then   $x^j - 1 = (x - 1)(x^{j-1} + \cdots + x + 1)$
and the second factor is a sum of $j$ odd numbers, hence odd, so
$\nu_2(x^j - 1) = \nu_2(x - 1) \le \nu_2(x^2 - 1) - 1 = \lambda$.
If $j$ is even, then 
$\nu_2(x^j - 1) = \nu_2(x^2 - 1) + \nu_2(j) - 1 = \lambda + \nu_2(j)$.
\end{proof}

The number
$$
\rho = \frac{r^{e_1}}{b^{f_1}}
$$
is an integer, since $\nu_{p_i}(\rho) = e_1 f_i - f_1 e_i \ge 0$ for every $i$, with equality
if and only if $i \le h_0$. So $\rho$ is coprime to $b_0$ and divisible by every prime
dividing $b_1$, and $\rho \ne 1$ because $b$ and $r$ are multiplicatively independent;
hence $\rho \ge 2$.

\begin{lemma}\label{lem:residue}
For $1 \le i \le h_0$, let
 $\lambda_i = \nu_{p_i}(\rho^{p_i - 1} - 1)$ if $p_i$ is odd and
$\lambda_i = \nu_2(\rho^2 - 1) - 1$ if $p_i = 2$, and put
$$
\Delta = \prod_{i=1}^{h_0} p_i^{\nu_{p_i}(\ell') + e_i - 1 + \lambda_i} .
$$
Let $q > \nu_{p_1}(\ell')$.   
Then every residue class modulo $b_0^q$, and in particular
every residue class modulo~$b^q$, contains at most 
$\Delta b_1^q + e_1 - 1$ of the numbers
$u_n$, $0 \le n < b^q$.
\end{lemma}

\begin{proof}
Write $n = e_1 k + t$ with $0 \le t < e_1$. 
Since $r^{e_1} = b^{f_1} \rho$, we have  
$$
\ell r^n =   \ell r^t \, b^{f_1 k} \rho^k    = b^{a_t + f_1 k}  u_t \rho^k .
$$
Set $c_k = \nu_b(u_t \rho^k)$. 
Then,
\begin{equation}\label{eq:progression}
a_{e_1 k + t} = a_t + f_1 k + c_k, \qquad u_{e_1 k + t} = \frac{u_t \, \rho^k}{b^{c_k}}
\qquad (0 \le t < e_1,\ k \ge 0).
\end{equation}
By~\eqref{eq:nub}, $c_k$ is non-decreasing in $k$, 
and since $p_i$ does not divide $\rho$
for~$i \le h_0$, $e_i c_k \le \nu_{p_i}(u_t)$ for~$i \le h_0$.
For each $t$ with $0 \le t < e_1$, consider the sequence 
$(u_{e_1 k + t})_{k \ge 0}$
given by \eqref{eq:progression}. 
 The numbers $u_n$, $0 \le n < b^q$,   are the terms of these
$e_1$ sequences with $0 \le k < b^q/e_1$.
It suffices to show that  each of
these sequences   has at most $\lceil \Delta b_1^q / e_1 \rceil$ terms in any residue class
modulo $b_0^q$, 
since 
$e_1 \lceil \Delta b_1^q / e_1 \rceil \le \Delta b_1^q + e_1 - 1$.

Fix $t$ and two integers $k,k'$, $0 \le k' < k < b^q/e_1$ with
$u_{e_1 k + t} \equiv u_{e_1 k' + t} \pmod{b_0^q}$, and put 
$$j = k - k'.
$$
Since $c_k \ge c_{k'}$,
$$
b^{c_k} \bigl( u_{e_1 k + t} - u_{e_1 k' + t} \bigr)
 = 
 u_t \, \rho^{k'} \bigl( \rho^j - b^{\,c_k - c_{k'}} \bigr),
$$
so $b_0^q \, b^{c_k}$ divides $u_t \rho^{k'} ( \rho^j - b^{c_k - c_{k'}} )$. 
For $i \le h_0$
the $p_i$-adic valuation of the right side is\linebreak
$\nu_{p_i}(u_t) + \nu_{p_i}( \rho^j - b^{\,c_k - c_{k'}} )$, 
because $p_i$ does not divide $\rho$.
We claim that $c_k = c_{k'}$. Suppose, for a contradiction, that $c_k > c_{k'}$.
Then $b^{c_k - c_{k'}}$ is divisible by $p_1$, so
$\rho^j - b^{c_k - c_{k'}} \equiv \rho^j \not\equiv 0 \pmod{p_1}$, and the
$p_1$-adic valuation of $u_t \rho^{k'} ( \rho^j - b^{c_k - c_{k'}} )$ is $\nu_{p_1}(u_t)$.
Since this number is divisible by $b_0^q \, b^{c_k}$, hence by $p_1^{e_1 q}$,
we get $\nu_{p_1}(u_t) \ge e_1 q$. But by Lemma~\ref{lem:val}(ii) and the hypothesis
$q > \nu_{p_1}(\ell')$,
$$
\nu_{p_1}(u_t) \le \nu_{p_1}(\ell') + e_1 - 1 < e_1 q ,
$$
a contradiction. Hence $c_k = c_{k'}$.
For every $i \le h_0$, by Lemma~\ref{lem:val}(ii)
and Lemma~\ref{lem:lte} with $x = \rho$ and $p = p_i$,
$$
e_i q \le e_i (q + c_k) \le \nu_{p_i}(u_t) + \nu_{p_i}(\rho^j - 1)
\le \nu_{p_i}(\ell') + e_i - 1 + \lambda_i + \nu_{p_i}(j) .
$$
Then, $j$ is a multiple of
$$
\prod_{i=1}^{h_0} p_i^{\max(0,\; e_i q - \nu_{p_i}(\ell') - e_i + 1 - \lambda_i)}
\ \ge\ \frac{b_0^q}{\Delta} .
$$
So all $k$ in $[0, b^q/e_1)$ with $u_{e_1 k + t}$ 
in a given residue class modulo $b_0^q$
are congruent modulo an    integer at least $b_0^q/\Delta$, and there are at most
$\lceil (b^q/e_1) / (b_0^q/\Delta) \rceil = \lceil \Delta b_1^q / e_1 \rceil$ of them.
\end{proof}

\begin{remark}
When $b_1 > 1$ the factor $b_1^q$ in Lemma~\ref{lem:residue} cannot be removed.
Take $b = 6$, $r = 10$ and $\ell = 1$, so that $u_n = 10^n$, $b_0 = 3$ and $b_1 = 2$.
For $q \le m < n < 6^q$ we have $u_n \equiv u_m \pmod{6^q}$ if and only if
$n \equiv m \pmod{3^{q-2}}$, so every residue class attained contains about
$9 \cdot 2^q$ of the numbers $u_n$; here $\Delta = 9$ and the lemma gives exactly this.
So the number of terms in a residue class is not bounded: it depends on $q$ and grows exponentially in $q$. 
\end{remark}

\subsection{Obedient positions}

Let $x \ge 0$ be an integer with representation  
$x = \sum_{k \ge 1} c_k b^{k-1}$, 
$0 \le c_k < b$,
in base $b$. Here, $c_k$ is the digit in position $k$.  
We say that a position $k \ge 2$ is \emph{obedient} for $x$ if
\begin{itemize}
\item[]  $b = 2$ and the pair of digits $c_k c_{k-1}$ is neither $00$ nor $11$; or
\item[]   $b \ge 3$ and the digit $c_k$ is neither $0$ nor $b - 1$.
\end{itemize}
If the position $k$ is obedient for $x$, then
\begin{equation}\label{eq:obedient}
\frac{1}{b} \, \Bigl| \sum_{j=0}^{b-1} \rme^{2 \pi \rmi j x / b^k} \Bigr| \le 2^{-1/2} .
\end{equation}
Indeed, let $y = \{x / b^k\} = c_k/b + c_{k-1}/b^2 + \cdots$. 
Summing the geometric progression,
the left side of~\eqref{eq:obedient} is $|\sin(\pi b y)| / (b |\sin(\pi y)|)$ when $y \ne 0$.
If $b = 2$, the left side is $|\cos(\pi y)|$ and $1/4 \le y \le 3/4$,
so $|\cos(\pi y)| \le \cos(\pi/4) = 2^{-1/2}$.
If $b \ge 3$, then $1/b \le y \le 1 - 1/b$ because $1 \le c_k \le b - 2$, so
$\sin(\pi y) \ge \sin(\pi/b)$. Since $b \sin(\pi/b)$ is increasing in $b$,
 the left side is at most
$$
\frac{1}{b \sin(\pi/b)} \le \frac{1}{3 \sin(\pi/3)} < 2^{-1/2}.$$

\begin{definition}     
Let $S$ be a set of positive integers. For $a \ge 0$, let $z_a(x)$ be
the number of $k$ in $S$ with $k \ge \max\{a, 2\}$ that are obedient for $x$.
\end{definition}

Lemma~\ref{lem:residue} bounds by $\Delta b_1^q + e_1 - 1$ the number of integers $n$ with
$0 \le n < b^q$ such that $u_n$ lies in a given residue class modulo $b^q$.
When $b_1 = 1$ this bound does not depend on  $q$, and it is what we need:
if a small proportion of the residues modulo $b^q$ have few obedient positions,
then also a small proportion of the numbers 
$u_n$, $0 \le n < b^q$, have few obedient positions.
When $b_1 > 1  $ the bound is too large for   our purposes.
The proportion of residues with few obedient positions that we can obtain is only a negative
power of $q$, which is not small enough to compensate the factor $b_1^q$.
And the bound cannot be improved, as the  remark after
Lemma~\ref{lem:residue} shows.
Instead, we use that the numbers $u_n$ lie in few residue classes.
By Lemma~\ref{lem:val}(iii), for $n$ large enough $u_n$ is
 a multiple of $b_1^q$, and only
$b_0^q$ of the $b^q$ residue classes modulo $b^q$ consist of multiples of $b_1^q$.
If a small proportion of these $b_0^q$ residues have
 few obedient positions, then, since each
of them contains at most about $\Delta b_1^q$ of the numbers $u_n$, 
also a small proportion of
the $b_0^q b_1^q = b^q$ numbers $u_n$ 
have few obedient positions.

When $b_1 \ge 2$,   
not every integer below $b^q$ is a multiple of $b_1^q$. 
The next lemma describes the digits in base $b$
of those that are: the residue of each digit modulo $b_1$
 is determined by the previous digits,
and the quotient of that digit by $b_1$ is  free.

\begin{lemma}\label{lem:digits}
Let $q \ge 1$. For an integer $x$ with $0 \le x < b^q$, let $d_1, \ldots, d_q$ be its digits in
base $b$, so $x = d_1 + d_2 b + \cdots + d_q b^{q-1}$, and write $d_j = \epsilon_j + b_1 \tau_j$ with
$0 \le \epsilon_j < b_1$ and $0 \le \tau_j < b_0$. 
Then the restriction of the map $x \mapsto (\tau_1, \ldots, \tau_q)$
 to the multiples of $b_1^q$
in $[0, b^q)$ is a bijection onto $\{0, \ldots, b_0 - 1\}^q$.
Moreover, if $b_1^q$ divides $x$, then each $\epsilon_j$ is determined by $d_1, \ldots, d_{j-1}$.
\end{lemma}

\begin{proof}
Put $x_0 = 0$ and $x_j = d_1 + d_2 b + \cdots + d_j b^{j-1}$ for $1 \le j \le q$, so $x_q = x$.
If $b_1^q$ divides $x$, then for every $j \le q$, $b_1^j$ divides $x$ and, since
$x \equiv x_j \pmod{b^j}$, it also divides $x_j$.  
Conversely, if $b_1^j$ divides $x_j$ for every $j \le q$,
then $b_1^q$ divides $x$. Now suppose that $b_1^{j-1}$ divides $x_{j-1}$. Since
$x_j = x_{j-1} + d_j b^{j-1}$ and $b^{j-1} = b_0^{\,j-1} b_1^{\,j-1}$,
$$
b_1^j \mid x_j \text{\ \  if and only if \ \ } b_1 \ \Big|\ \frac{x_{j-1}}{b_1^{\,j-1}} + d_j b_0^{\,j-1}
\text{\ \ if and only if \ \ } d_j \, b_0^{\,j-1} \equiv - \frac{x_{j-1}}{b_1^{\,j-1}} \pmod{b_1} .
$$
The integers $b_0$ and $b_1$ are coprime, so $b_0$ is invertible modulo $b_1$.
Hence the last condition determines $d_j$ modulo $b_1$.
This residue is $\epsilon_j$, and it depends only on $x_{j-1}$, 
that is, on $d_1, \ldots, d_{j-1}$.
Exactly $b_0$ digits $d_j$ in $[0, b)$ have this residue:
they are $d_j = \epsilon_j + b_1 \tau_j$ with $0 \le \tau_j < b_0$.
So, for each $j$, the digits $d_1, \ldots, d_{j-1}$ 
determine $\epsilon_j$ and leave $\tau_j$ free.
By induction on $j$, each choice of $(\tau_1, \ldots, \tau_q)$ gives exactly one multiple
of $b_1^q$ in $[0, b^q)$. This proves the lemma.
\end{proof}

We also need Hoeffding's inequality in a form where the events are not independent but
each has conditional probability at most $p$ given the earlier ones.

\needspace{5cm}
\begin{lemma}\label{lem:hoeffding}
Let $p$ be in $(0, 1)$, let $q$ and $T$ be positive integers, and   
let $w_1, \ldots, w_T$ be integers such that
$$
1 \le w_1 < w_2 < \cdots < w_T \le q .
$$
Let $\tau_1, \ldots, \tau_q$ be independent random variables with values in a finite set.
For $1 \le i \le T$, let $\zeta_i$ be a random
variable with values in $\{0, 1\}$ which is a  function of $\tau_1, \ldots, \tau_{w_i}$ and
satisfies
$$
\Prob[\zeta_i = 1 \mid \tau_1, \ldots, \tau_{w_i - 1}] \le p .
$$
Then, for every real number  
$z$ with $0 \le z \le (1 - p) T$, we have  
$$
\Prob[\zeta_1 + \cdots + \zeta_T \ge T - z] \le \exp\Bigl( - \frac{2 ((1 - p) T - z)^2}{T} \Bigr) .
$$
\end{lemma}

\begin{proof}
Let $s \ge 0$ and fix $i$. 
Since $\zeta_i$ takes only the values $0$ and $1$,
$$
\rme^{s \zeta_i} = 1 + (\rme^s - 1) \, \zeta_i .
$$
The conditional expectation of a random variable with values in $\{0, 1\}$ is the conditional
probability that it equals $1$. 
Taking conditional expectations in the identity above,
$$
\E[\rme^{s \zeta_i} \mid \tau_1, \ldots, \tau_{w_i - 1}]
= 
1 + (\rme^s - 1) \Prob[\zeta_i = 1 \mid \tau_1, \ldots, \tau_{w_i - 1}] \le 1 - p + p \, \rme^s .
$$
The inequality uses the hypothesis $\Prob[\zeta_i = 1 \mid \tau_1, \ldots, \tau_{w_i - 1}] \le p$
and that $\rme^s - 1 \ge 0$, which holds because $s \ge 0$.
The variables $\zeta_i$ are not independent, 
so their expectations cannot simply be multiplied.
Instead we condition. 
Since $\zeta_1, \ldots, \zeta_{i-1}$ are functions of $\tau_1, \ldots, \tau_{w_{i-1}}$ and
$w_{i-1} \le w_i - 1$, the factor $\rme^{s (\zeta_1 + \cdots + \zeta_{i-1})}$ is determined by
$\tau_1, \ldots, \tau_{w_i - 1}$ and comes out of the conditional expectation. Hence
$$
\E\bigl[ \rme^{s (\zeta_1 + \cdots + \zeta_i)} \bigr]
= \E\bigl[ \rme^{s (\zeta_1 + \cdots + \zeta_{i-1})} 
   \E[ \rme^{s \zeta_i} \mid \tau_1, \ldots, \tau_{w_i - 1} ] \bigr]
\le (1 - p + p \, \rme^s) \, \E\bigl[ \rme^{s (\zeta_1 + \cdots + \zeta_{i-1})} \bigr] ,
$$
and by induction
$\E[ \rme^{s (\zeta_1 + \cdots + \zeta_T)} ] \le (1 - p + p \, \rme^s)^T$.
This is the bound one would get for $T$ independent 
variables equal to $1$ with probability $p$
and to $0$ with probability $1 - p$.

Now we show that
$$
1 - p + p \rme^s \le \rme^{p s + s^2/8} .
$$
Let $\varphi(s) = \log(1 - p + p \, \rme^s)$. 
Then $\varphi(0)  = 0$  and
$\varphi'(s) = p \rme^s / (1 - p + p \, \rme^s)$, so $\varphi'(0) = p$. 
Writing $v = \varphi'(s)$, we have
$0 < v < 1$ and $\varphi''(s) = v (1 - v) \le 1/4$. 
By Taylor's formula,
$\varphi(s) \le p s + s^2/8$.
Then, 
$$
\E\bigl[ \rme^{s (\zeta_1 + \cdots + \zeta_T)} \bigr] \le \rme^{p s T + s^2 T/8} .
$$
Markov's inequality says that $\Prob[X \ge \lambda] \le \E[X] / \lambda$ for every non-negative
random variable $X$ and   every $\lambda > 0$.
 Since $s \ge 0$, the event
$\zeta_1 + \cdots + \zeta_T \ge T - z$ is contained in the event
$\rme^{s (\zeta_1 + \cdots + \zeta_T)} \ge \rme^{s (T - z)}$. 
  Applying Markov's inequality with
$X = \rme^{s (\zeta_1 + \cdots + \zeta_T)}$ and $\lambda = \rme^{s (T - z)}$,
$$
\Prob[\zeta_1 + \cdots + \zeta_T \ge T - z]
\le \rme^{-s(T - z)} \, \E[ \rme^{s (\zeta_1 + \cdots + \zeta_T)} ]
\le \exp\Bigl( - s \bigl( (1 - p) T - z \bigr) + \frac{s^2 T}{8} \Bigr) .
$$
This holds for every $s \ge 0$. 
 The exponent is a quadratic polynomial in $s$, 
 which is smallest
at $s = 4 ((1 - p) T - z)/T$; this value is non-negative because $z \le (1 - p) T$. 
For this $s$ the
exponent equals $- 2 ((1 - p) T - z)^2 / T$, 
which gives the stated  bound.
\end{proof}

\subsection{A counting lemma}

\begin{lemma}\label{lem:counting}
Let $S$ be sparse for base $b$ and let $q$ be an integer such that
$$
q \ge \max\{ q_S, \rme^{10} \}, \qquad q > \nu_{p_1}(\ell') \qquad\text{and}\qquad
\nu_b(\ell) + \nu_{p_1}(\ell') + \mu \, b^q \le b^{2q} .
$$
Then, with $\Delta$ as in Lemma~\ref{lem:residue},
$$
{\rm Card} \{ n : 0 \le n < b^q,\ z_{a_n}(\ell r^n) < 2.9 \log q \} \le 3 \Delta \, b^q q^{-1.3} .
$$
\end{lemma}

\begin{remark}
The quantity $z_{a_n}(\ell r^n)$ is equal to $z_{2}(\ell r^n)$. We put the index $a_n$    
to emphasize that $\ell r^n$ has the digit $0$ at the first $a_n$ positions in its 
base-$b$ representation.
\end{remark}

\begin{proof}
By Lemma~\ref{lem:val}(i), for $0 \le n < b^q$,
$$
0 \le a_n \le \nu_b(\ell) + \frac{\nu_{p_1}(\ell')}{e_1} + \mu n \le b^{2q} .
$$
Since $S$ is   sparse and $q \ge q_S$,
 each set $P_q(a_n)$, $0 \le n < b^q$,  has at  least
$30 \log q$ elements, and these sets take at  most $q^{3/2}$ distinct values.
Put 
$$
n_0 = e_1 (q + \nu_{p_1}(\ell')) \max_{1 \le i \le h} e_i.
$$ 
For $n \ge n_0$, let~$x_n$ be the
residue of $u_n$ modulo $b^q$ with $0 \le x_n < b^q$; 
by Lemma~\ref{lem:val}(iii), $b_1^q$   divides
$u_n$, hence~$x_n$.

Let $n \ge n_0$. Since $\ell r^n = b^{a_n} u_n$, 
the digit of $\ell r^n$ in position $i$ is $0$
for $i \le a_n$ and is the digit of $u_n$ in position 
$i - a_n$ for $i > a_n$; for
$i - a_n \le q$ the latter is the digit of $x_n$ in position $i - a_n$. 
Hence, for $i \in S$
with $a_n + 2 \le i \le a_n + q$, the position $i$ is obedient for $\ell r^n$ if and only if the
position $w = i - a_n$ is obedient for $x_n$; here $w$ 
belongs to  $P_q(a_n)$ and  $w \ge 2$. 
Therefore,
\begin{equation}\label{eq:zlower}
z_{a_n}(\ell r^n) \ge {\rm Card} \{ w \in P_q(a_n) : w \ge 2,\ \text{the position $w$ is obedient for $x_n$} \} .
\end{equation}
Fix one of the at most $q^{3/2}$ sets $P$ occurring as $P_q(a_n)$, $0 \le n < b^q$.
If $b \ge 3$, let $w_1 < w_2 < \cdots < w_T$ be the elements of $P \setminus \{1\}$; then
$T \ge 30 \log q - 1$.
If $b = 2$, list the elements of $P \setminus \{1\}$ 
in increasing order   and keep the first, the third,
the fifth,  \ldots of them; call them $w_1 < w_2 < \cdots < w_T$. 
Then  $w_{i+1} \ge w_i + 2$,
so the pairs of positions  $\{w_i, w_i - 1\}$ are pairwise disjoint, and
$$
T \ge \Bigl\lceil \frac{30 \log q - 1}{2} \Bigr\rceil \ge 15 \log q - \frac12 .
$$
Call an integer $x$ with $0 \le x < b^q$ and 
$b_1^q  \mid x$ \emph{bad for $P$} if fewer than
$2.9 \log q $ of the positions 
$w_1, \ldots,  w_T$ 
are obedient for  $x$.

\smallskip
\noindent\emph{Claim.}     
At most $b_0^q q^{-2.8}$ integers are bad for $P$.  
\smallskip 

Let $x$ be uniformly distributed among the $b_0^q$ 
integers in $[0, b^q)$ divisible by
$b_1^q$, and let   $d_1, \ldots, d_q$, 
$\epsilon_1, \ldots, \epsilon_q$ and $\tau_1, \ldots, \tau_q$
be as in Lemma~\ref{lem:digits}. 
Then, $\tau_1, \ldots, \tau_q$   are independent and
uniformly distributed on $\{0, \ldots, b_0 - 1\}$.
 For $1 \le i \le T$, let $\zeta_i = 1$ if the
position $w_i$ is not obedient   for $x$ and $\zeta_i = 0$ otherwise. 
The digits
$d_1, \ldots, d_{w_i}$ are functions of $\tau_1, \ldots, \tau_{w_i}$, so $\zeta_i$ is a
function  of $\tau_1, \ldots, \tau_{w_i}$. 
Given $\tau_1, \ldots, \tau_{w_i - 1}$, the digits
$d_1, \ldots, d_{w_i - 1}$   and the residue $\epsilon_{w_i}$ 
are determined, and
$d_{w_i} = \epsilon_{w_i} + b_1 \tau_{w_i}$, 
where $\tau_{w_i}$ is  independent of
$\tau_1, \ldots, \tau_{w_i - 1}$ and uniform   on $b_0$ values.
\smallskip

\noindent\emph{The case $b = 2$.} 
Here $b_0 = 2$ and $b_1 = 1$, and $d_{w_i} = \tau_{w_i}$ for $i=1, \ldots , T$.   
The position $w_i$ is not obedient
only if $d_{w_i} = d_{w_i - 1}$, 
which happens for one of the two values of $\tau_{w_i}$. 
So
$\Prob[\zeta_i = 1 \mid \tau_1, \ldots, \tau_{w_i - 1}] \le 1/2$. By Lemma~\ref{lem:hoeffding} with
$p = 1/2$ and $z = 2.9 \log q$,
$$
\Prob[\text{$x$ is bad for $P$}]
\le \Prob[\zeta_1 + \cdots + \zeta_T \ge T - 2.9 \log q]
\le \exp\Bigl( - \frac{2 (T/2 - 2.9 \log q)^2}{T} \Bigr) .
$$
The exponent is   increasing in $T$ for $T \ge 5.8 \log q$, 
so we may put 
$T = 15 \log q - 1/2$.
Since $\log q \ge 10$, one checks that
$2 (4.6 \log q - 1/4)^2 \ge 2.8 \log q \, (15 \log q - 1/2)$, 
so the probability is at most $q^{-2.8}$.

\smallskip
\noindent{\em The case $b \ge 3$.} The position $w_i$ is 
not obedient only if
$d_{w_i} \in \{0, b - 1\}$. 
Now $d_{w_i} = 0$ forces 
$\epsilon_{w_i} = 0$ and $\tau_{w_i} = 0$;
and $d_{w_i} = b - 1$ forces 
$\epsilon_{w_i} = b_1 - 1$ and $\tau_{w_i} = b_0 - 1$.
If $b_1 \ge 2$, these two cases exclude each other,
 so at most one of the $b_0 \ge 2$ values of
$\tau_{w_i}$ makes the position not obedient. 
If $b_1 = 1$, then $b_0 = b$ and at most two of the
$b \ge 3$ values of $\tau_{w_i}$ do. In both cases
$\Prob[\zeta_i = 1 \mid \tau_1, \ldots, \tau_{w_i - 1}] \le 2/3$. 
By Lemma~\ref{lem:hoeffding} with
$p = 2/3$ and $z = 2.9 \log q$,
$$
\Prob[\text{$x$ is bad for $P$}]
\le \Prob[\zeta_1 + \cdots + \zeta_T \ge T - 2.9 \log q]
\le \exp\Bigl( - \frac{2 (T/3 - 2.9 \log q)^2}{T} \Bigr) .
$$
The exponent is increasing in $T$ for $T \ge 8.7 \log q$, 
 so we may put $T = 30 \log q - 1$.
One checks that
$2 (7.1 \log q - 1/3)^2 \ge 2.8 \log q \, (30 \log q - 1)$, 
so the probability is at most $q^{-2.8}$.
This proves the claim.

Now let $n \ge n_0$ with $z_{a_n}(\ell r^n) < 2.9 \log q$. 
By~\eqref{eq:zlower}, fewer than
$2.9 \log q$ of the positions $w_i$ are  obedient for    $x_n$, where
the $w_i$ are built from 
$P = P_q(a_n)$; so   $x_n$ is bad for $P_q(a_n)$. 
Recall that these sets $P_q(a_n)$ take at  most $q^{3/2}$ distinct values.     
By Lemma~\ref{lem:residue}, and since 
$\Delta \ge p_1^{e_1 - 1} \ge e_1 - 1$, each residue class     
modulo $b^q$ contains  at most 
$\Delta b_1^q + e_1 - 1 \le 2 \Delta b_1^q$ 
of the numbers $u_n$,
$0 \le n < b^q$. Hence
$$
{\rm Card} \{ n : 0 \le n < b^q,\ z_{a_n}(\ell r^n) < 2.9 \log q \}
\le n_0 + q^{3/2} \cdot 2 \Delta b_1^q \cdot b_0^q q^{-2.8}
= n_0 + 2 \Delta \, b^q q^{-1.3} .
$$
Finally, $e_1 \le \log_2 b$ and $\max_i e_i \le \log_2 b$, so
$n_0 < 
2 q (\log_2 b)^2 
\le 4 q b 
\le \Delta  b^q q^{-1.3}$
 for $q \ge \rme^{10}$.
\end{proof}

\begin{remark}
When $b_1 = 1$, $b_1^q = 1$ divides every $u_n$, 
so one can take $n_0 = 0$ in the proof and
the bound becomes $(\Delta + e_1 - 1) \, b^q q^{-1.3}$. 
For $b = 2$ this is
$\Delta_r \, 2^q q^{-1.3}$ as in~\cite{BeLew26}.
\end{remark}

\subsection{Sums of the Fourier transform of $\eta$} \label{sec:normal}

For the rest of this section, $S$ is sparse for base $b$ and $r \ge 2$ is an integer
multiplicatively independent of $b$.
The numbers $a_n$, $u_n$, $\ell'$ and $\Delta$ 
of the previous sections depend on the positive
integer $\ell$, which now varies.

The constants $30$ and $2.9$ in the definition of sparse and in Lemma~\ref{lem:counting}
do not depend on $b$.
They are chosen so that the bound in the next lemma has an exponent of $\log N$ larger
than $1$, which is what the proof of Theorem~\ref{thm:normal} requires.
They are the same as in~\cite{BeLew26}.

\begin{lemma}\label{lem:combined}
Let $S$ be sparse for base $b$, let $\ell$ be a positive integer and let $N \ge 2$ be an integer such that
$q = \lfloor \log_b N \rfloor + 1$ satisfies
$$
q \ge \max\{ q_S, \rme^{10} \}, \qquad q > \nu_{p_1}(\ell') \qquad\text{and}\qquad
\nu_b(\ell) + \nu_{p_1}(\ell') + \mu \, b^q \le b^{2q} .
$$
Then, with $\Delta$ as in  Lemma~\ref{lem:residue},
$$
\sum_{n=0}^{N-1} \prod_{k \in S} \frac{1}{b} 
\Bigl| \sum_{j=0}^{b-1} \rme^{2 \pi \rmi j \ell r^n / b^k} \Bigr| 
\le 4  b  \Delta  \frac{N}{(\log_b N)^{1.005}} .
$$
\end{lemma}

\begin{proof}
Since $N < b^q$ and all the terms are non-negative, 
the sum is at most the same sum over
$0 \le n < b^q$. By Lemma~\ref{lem:counting}, 
at most $3 \Delta \, b^q q^{-1.3}$ integers $n$ with
$0 \le n < b^q$ have $z_{a_n}(\ell r^n) < 2.9 \log q$; 
for these we bound the product by~$1$.

Let $0 \le n < b^q$ with $z_{a_n}(\ell r^n) \ge 2.9 \log q$. 
For each $k \in S$ that is obedient for
$\ell r^n$, the factor with index $k$ in the product 
is at most $2^{-1/2}$ by~\eqref{eq:obedient},
and all the other factors are at most~$1$.
Hence
$$
\prod_{k \in S} \frac1b \Bigl| \sum_{j=0}^{b-1} \rme^{2 \pi \rmi j \ell r^n / b^k} \Bigr| \le 2^{- z_{a_n}(\ell r^n)/2}
\le 2^{-1.45 \log q} = q^{-1.45 \log 2} \le q^{-1.005} .
$$
Therefore, since $\Delta \ge 1$,
$$
\sum_{n=0}^{N-1} \ \prod_{k \in S} \frac1b \Bigl| \sum_{j=0}^{b-1} \rme^{2 \pi \rmi j \ell r^n / b^k} \Bigr|
\le 3 \Delta b^q q^{-1.3} + b^q q^{-1.005} 
\le 4 \Delta  b^q q^{-1.005} ,
$$
and the lemma follows from $b^q \le b N$ and $q > \log_b N$.
\end{proof}

For a positive integer $g$, the number $\gcd(g, b^g)$ is the largest
divisor of $g$ all of whose prime factors divide $b$,
 that is,
$\gcd(g, b^g) = \prod_{p \mid b} p^{\nu_p(g)}$,
 the product being over the primes  $p$ dividing $b$.

\begin{lemma}\label{lem:gcd}
For every integer $N \ge 1$ and every real number $T \ge 1$,
$$
{\rm Card} \{ 1 \le g \le N : \gcd(g, b^g) > T \} 
\le \frac{N}{\sqrt{T}} \prod_{p \mid b} \frac{1}{1 - p^{-1/2}}
$$
and
$$
\sum_{\substack{1 \le g \le N \\ \gcd(g, b^g) \le T}} \gcd(g, b^g) 
\le N \prod_{p \mid b} (1 + \log_p T) .
$$
\end{lemma}

\begin{proof}
Let $d$ be a positive integer all of whose prime factors divide $b$. 
If $\gcd(g, b^g) = d$ then
$d$ divides~$g$, so at most $N/d$ integers $g$ with 
$1 \le g \le N$ have $\gcd(g, b^g) = d$.
Summing over such $d$ with   $d > T$,
$$
{\rm Card} \{ 1 \le g \le N : \gcd(g, b^g) > T \} 
\le \sum_{d > T} \frac{N}{d}
\le \frac{N}{\sqrt{T}} \sum_{d} \frac{1}{\sqrt{d}}
= \frac{N}{\sqrt{T}} \prod_{p \mid b} \ \sum_{x \ge 0} p^{-x/2} .
$$
For the second inequality,
$$
\sum_{\substack{1 \le g \le N \\ \gcd(g, b^g) \le T}} \gcd(g, b^g) 
\le \sum_{d \le T} d \cdot \frac{N}{d}
= N \cdot {\rm Card} \{ d : d \le T \} ,     
$$
and $d \le T$ forces the exponent of each prime $p$ dividing $b$ in $d$ to be at most
$\log_p T$, so there are at most $\prod_{p \mid b} (1 + \log_p T)$ such $d$.
\end{proof}

Recall that $\eta$ is the probability measure on ${\mathcal C}(S)$ which is the distribution of     
$x = \sum_{k \in S} \omega_k b^{-k}$ when the digits $\omega_k$, $k \in S$, are independent and each takes     
the values $0, \ldots, b - 1$ with uniform  
probability $1/b$.  
Consequently, the Fourier transform of $\eta$ is a product:     
for every integer~$t$,
\begin{equation}\label{eq:fourier}
{\widehat \eta}(t) = \int \rme^{2 \pi \rmi t x} \, d\eta(x) = \prod_{k \in S} \ \frac1b \sum_{j=0}^{b-1} \rme^{2 \pi \rmi j t / b^k} ,   
\quad\text{hence}\quad
\Bigl| \int \rme^{2 \pi \rmi t x} \, d\eta(x) \Bigr| = \prod_{k \in S} \frac1b \Bigl| \sum_{j=0}^{b-1} \rme^{2 \pi \rmi j t / b^k} \Bigr| .
\end{equation}

\begin{lemma}\label{lem:L2}
Let $m$ be a non-zero integer. 
For every sufficiently large integer $N$
(depending on $S$, $b$, $r$ and $m$),
$$
\int \Bigl| \frac1N \sum_{n=1}^{N} \rme^{2 \pi \rmi m r^n x} \Bigr|^2 d\eta(x) 
\le \frac{1}{(\log N)^{1.001}} .
$$
\end{lemma}

\begin{proof}
Expanding the square and using~\eqref{eq:fourier},
$$
\int \Bigl| \sum_{n=1}^{N} \rme^{2 \pi \rmi m r^n x} \Bigr|^2 d\eta(x)
= \sum_{n=1}^{N} \sum_{v=1}^{N} \int \rme^{2 \pi \rmi m (r^n - r^{v}) x} d\eta(x)
\le \sum_{n=1}^{N} \sum_{v=1}^{N} 
     \prod_{k \in S} \frac{1}{b} \Bigl| \sum_{j=0}^{b-1} \rme^{2 \pi \rmi j m (r^n - r^{v}) / b^k} \Bigr| .
$$
The terms with $n = v$ contribute $N$. 
For $n > v$ put $g = n - v$ and
$\ell_g = |m| (r^g - 1)$, a positive integer, 
so that   $|m (r^n - r^{v})| = \ell_g r^{v}$.
Since all  the terms are non-negative,
\begin{equation}\label{eq:double}
\int \Bigl| \sum_{n=1}^{N} \rme^{2 \pi \rmi m r^n x} \Bigr|^2 d\eta(x)
\le N + 2 \sum_{g=1}^{N-1} \sum_{n=0}^{N-1} 
    \prod_{k \in S} \frac{1}{b} \Bigl| \sum_{j=0}^{b-1} \rme^{2 \pi \rmi j \ell_g r^n / b^k} \Bigr| .
\end{equation}
We first bound the   valuations of $\ell_g$. 
If $p_i$ divides $r$  then 
$\nu_{p_i}(r^g - 1) = 0$.
By Lemma~\ref{lem:lte} applied  with $x = r$ and with
 each prime $p_i$ that does not  divide $r$,
there is an integer $\Lambda \ge 0$,  
depending only on $b$ and $r$,  such that
$\nu_{p_i}(r^g - 1) \le \Lambda + \nu_{p_i}(g)$ 
 for every $g \ge 1$ and every such $i$. 
 Hence, for every
$g \ge 1$ and $1 \le i \le h$,
\begin{equation}\label{eq:valell}
\nu_{p_i}(\ell_g) \le \nu_{p_i}(m) + \Lambda + \nu_{p_i}(g) .
\end{equation}
Let  $\ell_g' = \ell_g / b^{\nu_b(\ell_g)}$ 
and  let $\Delta_g$
 be   the  number $\Delta$ of
Lemma~\ref{lem:residue} for $\ell = \ell_g$. 
Since   $\nu_{p_i}(\ell_g') \le \nu_{p_i}(\ell_g)$, by~\eqref{eq:valell},
\begin{equation}\label{eq:deltag}
\Delta_g = \prod_{i=1}^{h_0} p_i^{\,\nu_{p_i}(\ell_g') + e_i - 1 + \lambda_i}
\le A \, \gcd(g, b^g) ,
\qquad\text{where } A = \prod_{i=1}^{h_0} p_i^{\,\nu_{p_i}(m) + \Lambda + e_i - 1 + \lambda_i} .
\end{equation}
We consider separately the integers $g$ with $1 \le g \le N - 1$ for which
$\gcd(g, b^g)$ is at most $(\log N)^4$ and those for which it is larger.
For the integers $g$ with $\gcd(g, b^g) \le (\log N)^4$,
 we have $p_1^{\nu_{p_1}(g)} \le (\log N)^4$, so   by~\eqref{eq:valell}
$$
\nu_{p_1}(\ell_g') \le \nu_{p_1}(\ell_g) \le \nu_{p_1}(m) + \Lambda + 4 \log_2 \log N ,
$$
and $\nu_b(\ell_g) \le \nu_{p_1}(\ell_g)$ satisfies the same bound. Hence, if $q = \lfloor \log_b N \rfloor + 1$  
is large enough that
$$
q \ge \max\{ q_S, \rme^{10} \}, \qquad q 
> \nu_{p_1}(m) + \Lambda + 4 \log_2 \log N , \qquad
2 \bigl( \nu_{p_1}(m) + \Lambda + 4 \log_2 \log N \bigr) + \mu \, b^q \le b^{2q} ,
$$
then the hypotheses of Lemma~\ref{lem:combined} hold for
 $\ell = \ell_g$, and by~\eqref{eq:deltag},
$$
\sum_{n=0}^{N-1} \ \prod_{k \in S} \frac1b \Bigl| \sum_{j=0}^{b-1} \rme^{2 \pi \rmi j \ell_g r^n / b^k} \Bigr|
\le 4 \, b \, \Delta_g \frac{N}{(\log_b N)^{1.005}}
\le 4 \, b \, A \, (\log b)^{1.005} \gcd(g, b^g) \frac{N}{(\log N)^{1.005}} .
$$
By the second inequality of Lemma~\ref{lem:gcd} 
with $T = (\log N)^4$, the sum of these bounds over
all such $g$ is at most
$$
4 \, b \, A \, (\log b)^{1.005} \, \frac{N^2}{(\log N)^{1.005}} \prod_{p \mid b} (1 + 4 \log_p \log N) .
$$

For the  integers $g$ with 
$\gcd(g, b^g) > (\log N)^4$,
 we bound each product by $1$,  
so each inner sum in~\eqref{eq:double} is   at most $N$. 
By the
first inequality of Lemma~\ref{lem:gcd} with $T = (\log N)^4$, 
the number of such $g$ is at most
$N (\log N)^{-2} \prod_{p \mid b} (1 - p^{-1/2})^{-1}$, 
so their total    contribution is at most
$$
\frac{N^2}{(\log N)^2} \prod_{p \mid b} \frac{1}{1 - p^{-1/2}} .
$$

Putting the   two cases   in~\eqref{eq:double}   and dividing by $N^2 $,
$$
\int \Bigl| \frac1N \sum_{n=1}^{N} \rme^{2 \pi \rmi m r^n x} \Bigr|^2 d\eta(x)
\le 
\frac1N + \frac{8  b A (\log b)^{1.005}}{(\log N)^{1.005}} \prod_{p \mid b} (1 + 4 \log_p \log N)
+ \frac{2}{(\log N)^2} \prod_{p \mid b} \frac{1}{1 - p^{-1/2}} ,
$$
and the right side is at most $(\log N)^{-1.001 } $ for every sufficiently large $N$.
\end{proof}
\bigskip

\begin{proof}[Proof of Theorem~\ref{thm:normal}]
Fix an integer $r \ge 2$ multiplicatively independent of $b$.  
By Lemma~\ref{lem:L2}, for every   non-zero integer~$m$, 
there is an integer $N_0$, depending only on $r$,  
   such that
$$
\sum_{N \ge 1} \frac1N \int \Bigl| \frac{1}{N} \sum_{n=1}^{N} \rme^{2 \pi \rmi m r^n x} \Bigr|^2 d\eta(x)
\le \sum_{N < N_0} \frac{1}{N} + \sum_{N \ge N_0} \frac{1}{N (\log N)^{1.001}} 
< \infty .
$$
By the theorem of Davenport, Erd\H{o}s and LeVeque~\cite{DaErLe63}
in the form valid for an arbitrary Borel probability measure~\cite[Lemma~1.8]{BuLiv2},  
for $\eta$-almost every $\xi$, 
the sequence $(r^n \xi)_{n \ge 1}$ is uniformly distributed modulo one, that is, $\xi$ is normal
to base $r$~\cite[Theorem~4.14]{BuLiv2}.    
There are countably many integers $r$, 
so $\eta$-almost every $x$ is normal to every integer base 
$r \ge 2$ multiplicatively independent of $b$.

Finally, $S$ is infinite by Condition (H1), so every point has $\eta$-measure zero, and a set of
full $\eta$-measure is uncountable.
\end{proof}

\begin{remark}
Theorem~\ref{thm:normal} does not use that $S$ has density zero. 
For the entropy, note that
the block of~$n$ digits of $\xi \in  {\mathcal C}(S)$ in positions
 $a + 1, \ldots, a + n$ has
digit $0$ outside the positions $a + w$, $w \in P_n(a)$, 
and an arbitrary digit at these positions. Hence
$$
p(n, \xi, b) \le \sum_{P} b^{{\rm Card} \, P} ,
$$
where $P$ runs over the distinct sets $P_n(a)$,  $a \ge 0$. 
So every $\xi \in {\mathcal C}(S)$ has
$E(\xi, b) = 0$ as soon as the number of 
distinct sets $P_n(a)$, $a \ge 0$, is $\rme^{o(n)}$ and
$\max_{a \ge 0}  {\rm Card} \, P_n(a) =  o(n)$.
\end{remark}

\section{Proof of Theorem~\ref{thm:main}}\label{sec:example}

For a positive integer $j$ let $M(j) = 1$ if $j < b^3$, and for $j \ge b^3$ let $M(j)$ be the
largest power of $2$ that is at most
$$
\max\Bigl\{ 1, \ \frac{\log_b j}{100 \log \log_b j} \Bigr\} .
$$
Let
$$
S = \{ j \ge 1 : M(j) \text{ divides  } j \} .
$$
Since $x / \log x$ is increasing for $x \ge \rme$, 
the function $M$ is non-decreasing.
 Its values are
powers of $2$, so $M(j)$ divides $M(j')$ 
whenever $j \le j'$. 
Moreover, for $j \ge b^3$,
\begin{equation}\label{eq:Mbounds}
\frac{\log_b j}{200 \log \log_b j} < M(j) \le \max\Bigl\{ 1, \ \frac{\log_b j}{100 \log \log_b j} \Bigr\} .
\end{equation}
We say that an integer $t \ge 2$ is a \emph{jump} if
 $M(t) > M(t-1)$; then $M(t) \ge 2 M(t-1)$.
Since $M(j) = 1$ for $j \le b^3$, every jump $t$ satisfies $t - 1 \ge b^3$.

\begin{lemma}\label{lem:Ssparse}
The set $S$ is sparse for base $b$.
\end{lemma}

\begin{proof}
\emph{Density zero.} Let $x \ge b^6$. 
Every $j \in S$ with $j \ge \sqrt{x}$ is a multiple of $M(j)$,
hence of $M(\lceil \sqrt{x} \rceil)$. So $S$ has at most 
$\sqrt{x} + x / M(\lceil \sqrt{x} \rceil)$ elements
up to $x$.
Since $M(\lceil \sqrt{x} \rceil)$ tends   
to infinity with $x$  by~\eqref{eq:Mbounds}, we deduce that    
$S$ has zero density.   

\emph{Condition (H1).} Let $q \ge 2$   and $0 \le a \le b^{2q}$, 
and let $M_0 = M(a + q)$. 
Every multiple $j$
of $M_0$ with $a < j \le a + q$ belongs to $S$, 
because $M(j)$ divides $M_0$; there are at least
$q / M_0 - 1$ of them. If $M_0 = 1$ this is at least 
$30 \log q$ for $q$ large. 
Otherwise, since
$a + q \le b^{2q+1}$ and $x / \log x$ is increasing, 
\eqref{eq:Mbounds} gives
$M_0   \le (2q + 1) / (100 \log(2q + 1))$, 
and
$$
\frac{q}{M_0} - 1 \ge \frac{100 \, q \log(2q + 1)}{2q + 1} - 1 \ge \frac{100}{3} \log q - 1
\ge 30 \log q ,
$$
because $2q + 1 \le 3q$    and    $(10/3) \log q \ge 1$.

\emph{Condition (H2).} For $j \le b^{2q} + q$ we have $M(j) \le q$, 
as above. Let $0 \le a \le b^{2q}$.
If there is no jump~$t$ with $a + 2 \le t \le a + q$, 
then $M$ is constant on $[a+1, a + q]$, equal to
a power of $2$, say $M_0 \le q$, and 
$P_q(a) = \{ w \in \{1, \ldots, q\} : M_0 \text{ divides } a + w \}$ is
determined by $M_0$ and by the residue of $a$ modulo $M_0$. 
This gives at most
$\sum_{M_0 \le q} M_0 \le 2q$ sets. Otherwise $t - q \le a \le t - 2$ for some jump $t \le b^{2q} + q$,
which leaves at most $q$ values of $a$ for each jump. 
Each jump at least doubles $M$, and $M \le q$
up to $b^{2q} + q$, so there are at most $\log_2 q$ jumps up to $b^{2q} + q$.
 Hence the sets $P_q(a)$,
$0 \le a \le b^{2q}$, take at most $2q + q \log_2 q$ distinct values, which is at most $q^{3/2}$ for
$q$ large.
\end{proof}

\begin{lemma}\label{lem:Scomplexity}
For every sufficiently large integer $n$,
\begin{enumerate}[(a)]
\item for every $a \ge 0$, the set $P_n(a)$ has at most 
$500 (\log b)  n \log \log n / \log n$ elements;

\item the sets $P_n(a)$, $a \ge 0$, take at most $10 n^3$ distinct values.
\end{enumerate}
\end{lemma}

\begin{proof}
(a) Let $a \ge 0$. At most $\sqrt{n}$ elements of $S$ 
in $[a+1, a + n]$ are smaller than $\sqrt{n}$.
The others are multiples of $M(\lceil \sqrt{n} \rceil)$, 
so there are at most
$n / M(\lceil \sqrt{n} \rceil) + 1$ of them. 
Since $\log_b \lceil \sqrt{n} \rceil \ge (\log_b n)/2$ and
$x / \log x$ is increasing,~\eqref{eq:Mbounds} gives
$$
M(\lceil \sqrt{n} \rceil) > 
\frac{(\log_b n)/2}{200 \log((\log_b n)/2)} \ge \frac{\log_b n}{400 \log \log_b n} .
$$
Hence
$$
{\rm Card} \, P_n(a) \le \sqrt{n} + 1 + \frac{400  n \log \log_b n}{\log_b n}
= \sqrt{n} + 1 + 400 (\log b) \cdot \frac{n \log \log_b n}{\log n} ,
$$
which is at most $500 (\log b)  n \log \log n / \log n$ for $n$ large.

(b) Consider the sets 
$\{ w \in \{1, \ldots, n\} : M_0 \text{ divides } a + w \}$, 
where $M_0$ is a power
of $2$ and $a \ge 0$. For $M_0 \le n$ such a set is determined 
by $M_0$ and by the residue of $a$ modulo
$M_0$, which gives at most $\sum_{M_0 \le n} M_0  \le 2n$ sets; 
for $M_0 > n$ it has at most one element,
which gives at most $n + 1$ sets. 
So there are at most $3n + 1$ of these sets.

Let $a \ge 0$. If there is no jump $t$ with
 $a + 2 \le t \le a + n$, then $M$ is constant on
$[a+1, a + n]$ and $P_n(a)$ is one of these $3n + 1$ sets.
 If there is exactly one such jump $t$, then
$M$ is constant on $[a+1, t - 1]$ and on $[t, a + n]$, so 
$P_n(a)$ is determined by $t - a$, which takes
at most $n$ values, and by two of these $3n + 1$ sets; this gives at most $n (3n + 1)^2$ sets.

It remains to consider the $a$ for which there are two jumps 
$t < t'$ with $a + 2 \le t < t' \le a + n$.
We claim that $t' \ge 2t$. Indeed, put $x = \log_b(t - 1)$ and $x' = \log_b t'$, so $x \ge 3$.
Since $M(t - 1)$ is the largest power of $2$ at most $\max\{1, x / (100 \log x)\}$ and
$M(t) \ge 2 M(t - 1)$, we have $x / (100 \log x) < M(t)$. Since $t'$ is a jump,
$$
\frac{x'}{100 \log x'} \ge M(t') \ge 2 M(t' - 1) \ge 2 M(t) .
$$
Therefore $x' / \log x' > 2 x / \log x$. If we had $t' < 2t$, then $x' \le x + 2$ and
$$
\frac{x'}{\log x'} \le \frac{x + 2}{\log(x + 2)} \le \frac{2 x}{\log x} ,
$$
a contradiction.
So $t' \ge 2t$, and then $t \le t' - t < n$ and $a < t < n$:
 there are at most $n$ such~$a$.
In total the sets $P_n(a)$, $a \ge 0$, take at most 
$3n + 1 + n (3n + 1)^2 + n \le 10 \, n^3$ distinct
values, for~$n \ge 7$.
\end{proof}

\begin{proof}[Proof of Theorem~\ref{thm:main}]
By Lemma~\ref{lem:Ssparse} and Theorem~\ref{thm:normal}, 
uncountably many numbers in ${\mathcal C}(S)$
are normal to every integer base multiplicatively    independent of $b$.
Let $\xi \in {\mathcal C}(S)$. The block of $n$
 digits of $\xi$ in positions $a + 1,  \ldots, a + n$ has
digit $0$ outside the positions $a + w$, 
$w \in P_n(a)$, and an arbitrary digit at these positions.
Hence $p(n, \xi, b) \le \sum_P b^{{\rm Card} \, P}$, 
where $P$ runs over the distinct sets   $P_n(a)$, $a \ge 0$,
and by Lemma~\ref{lem:Scomplexity}, for $n$ large,
$$
p(n, \xi, b) \le 10 n^3 \cdot b^{500  (\log b)  n \log \log n / \log n}
\le b^{501  (\log b)  n \log \log n / \log n} .
$$
So $E(\xi, b) = 0$ for every $\xi \in {\mathcal C}(S)$.
\end{proof}

\section{Proof of Theorem~\ref{thm:liouville} and~\ref{thm:cantorae}}\label{sec:liouville}

\subsection{Proof of Theorem~\ref{thm:liouville}}

The real numbers in Theorem~\ref{thm:liouville} and in 
Theorem~\ref{thm:cantorae} have the digit $0$ at all positions outside a set
$S$ with very long gaps, and independent random digits at the positions in $S$.
Cutting the expansion at the beginning of a gap  
gives very good rational approximations, see Lemma~\ref{lem:cut}. 
A set that is sparse for base $b$ has  no long gaps, 
because Condition~(H1) is required
for every $a$ with $0 \le a \le  b^{2q}$.
But for the bases $r$ such that some prime factor of $b$ does not divide $r$, 
the quantity $\mu$ defined in Subsection~\ref{Arbbase} is equal to $0$, thus   
the proof of Theorem~\ref{thm:normal} uses Condition~(H1) 
only for very small values of $a$,
and this is compatible with long gaps.

\begin{lemma}\label{lem:cut}
Let $b \ge 2$ be an integer and let $S$ be a set of positive integers that satisfies (L2).
Then every irrational number in ${\mathcal C}(b, S)$ is a Liouville number.
\end{lemma}

\begin{proof}
Let $\xi = \sum_{k \in S} \omega_k b^{-k}$ be an irrational number in ${\mathcal C}(b, S)$.
Let $u \ge 1$ be an integer. By (L2) there is an integer $t \ge 1$ 
such that $S$ has no element in $(t, (u+1) t]$.
The number 
\[
p = b^t \sum_{k \in S, \, k \le t} \omega_k b^{-k}
\] is an integer.
Since $S$ has no element in $(t, (u+1) t]$,
\begin{equation}\label{eq:truncation}
0 \le \xi - \frac{p}{b^t} = \sum_{k \in S, \, k > (u+1) t} \omega_k b^{-k}
\le \sum_{k > (u+1) t} (b - 1) \, b^{-k} = b^{-(u+1) t} < (b^t)^{-u} .
\end{equation}
Since $b^t \ge 2$,  the number $\xi$ is a  Liouville number.
\end{proof}

\begin{proposition}\label{prop:notnormal}
Let $b \ge 2$ be an integer and let $S$ be a set of positive integers that satisfies (L2).
Let $r \ge 2$ be an integer such that every prime factor of $b$ divides $r$.
Then no number in ${\mathcal C}(b, S)$ is normal to base $r$.
\end{proposition}

\begin{proof}
Let $d \ge 1$ be an integer such that $b$ divides $r^d$.
Let $\xi = \sum_{k \in S} \omega_k b^{-k}$ be in ${\mathcal C}(b, S)$.
Let $u$ be an integer with $u \log_r b \ge 4 d + 2$, and let $t \ge 1$ be an integer, given by (L2),
such that $S$ has no element in $(t, (u+1) t]$.
As in~\eqref{eq:truncation}, the integer $p = b^t \sum_{k \in S, \, k \le t} \omega_k b^{-k}$ satisfies
$$
0 \le \xi - \frac{p}{b^t} \le b^{-u t} .
$$
Put $N = \lfloor u t \log_r b \rfloor - 1$, so that $r^{N+1} \le b^{u t}$ and
$$
N \ge u t \log_r b - 2  \ge 4 d t .
$$
Let $n$ be an integer with $d t \le n \le N - 1$.
Since $b^t$ divides $r^{d t}$, the number $r^n p / b^t$ is an integer. 
And
$$
0 \le r^n \Bigl( \xi - \frac{p}{b^t} \Bigr) \le r^{N-1} b^{-u t} \le r^{-2} .
$$
Hence, the fractional part of $r^n \xi$ is at most $r^{-2}$, which is less than $1/r$, and the
digit at position $n + 1$ in the base-$r$ expansion of $\xi$, which is
$\lfloor r \{ r^n \xi \} \rfloor$, is equal to $0$.
So at least $N - d t \ge 3N/4$ of the first $N$ digits of $\xi$ in base $r$ are equal to~$0$.
Since $N \ge u \log_r b - 2$, this happens for   arbitrarily large $N$.
In a number that is normal to base $r$ the frequency of the digit $0$ exists and is equal to $1/r \le 1/2$.   
Therefore $\xi$ is not normal to base $r$.
\end{proof}
\bigskip

\begin{proof}[Proof of Theorem~\ref{thm:liouville}]
Lemma~\ref{lem:cut} ensures every irrational in ${\mathcal C}(b, S)$ is Liouville.
By Proposition~\ref{prop:notnormal}, 
no number in ${\mathcal C}(b, S)$ is normal to a base $r$
such that every prime factor of~$b$ divides~$r$.
It  remains to prove that $\eta$-almost every number in
${\mathcal C}(b, S)$ is normal to every base $r$ 
such that some prime factor of   $b$ does not divide $r$.
Fix such an integer $r \ge 2$.
Then $b$ and $r$ are multiplicatively independent  
We use the notation of Subsection~\ref{Arbbase}.
The prime factor of $b$ that does not divide $r$ is some $p_i$ with $e_i \ge 1$ and $f_i = 0$,
hence $\mu = 0$, and Lemma~\ref{lem:val}(i) gives, 
for every positive integer $\ell$ and every
$n \ge 0$,
\begin{equation}\label{eq:shiftbounded}
0 \le a_n \le \nu_b(\ell) + \nu_{p_1}(\ell') .
\end{equation}
So the shifts $a_n$ are bounded independently of $n$.

For every integer $q \ge \rme^{10}$ for which (L1) holds 
and every positive integer $\ell$ such that
\begin{equation}\label{eq:smallshift}
\nu_b(\ell) + \nu_{p_1}(\ell') \le 15 \log q , 
\end{equation}
each set $P_q(a_n)$, $0 \le n < b^q$, 
has at least $30 \log q$ elements, and each $P_q(a_n)$  take at
most $q^{3/2}$ distinct values.
Observe  that~\eqref{eq:smallshift} implies $\nu_{p_1}(\ell') < q$.
Consequently, the conclusions of Lemma~\ref{lem:counting} 
and of Lemma~\ref{lem:combined} hold for $S$,
for every such $q$ and $\ell$, with the same proofs.

It remains to check that, in the proof of 
Lemma~\ref{lem:L2}, Lemma~\ref{lem:combined} can
be applied to $\ell = \ell_g$ for the integers $g$ with $\gcd(g, b^g) \le (\log N)^4$.
Let $m$ be a non-zero integer, let $N$ be large and $q = \lfloor \log_b N \rfloor + 1$.
As shown there, for these $g$ both $\nu_b(\ell_g)$ and $\nu_{p_1}(\ell_g')$ are at most
$\nu_{p_1}(m) + \Lambda + 4 \log_2 \log N$.
Since $N < b^q$, we have $\log_2 \log N < \log_2 q + \log_2 \log b$, and
$ 8 \log_2 q < 11.6 \log q $. Hence
$$
\nu_b(\ell_g) + \nu_{p_1}(\ell_g') \le 2 \bigl( \nu_{p_1}(m) + \Lambda \bigr) + 8 \log_2 \log b + 11.6 \log q
\le 15 \log q
$$
for every sufficiently large $N$, depending on $b$, $r$ and $m$.
This is~\eqref{eq:smallshift} for $ \ell = \ell_g$.
The rest of the proof of Lemma~\ref{lem:L2} is  unchanged, 
so its conclusion holds for $S$.
The proof of Theorem~\ref{thm:normal} then applies and 
shows that $\eta$-almost every number
in ${\mathcal C}(b, S)$ is normal to base $r$.
There are countably many bases $r$, so  
$\eta$-almost every number in ${\mathcal C}(b, S)$ is
normal to all of them.
\end{proof}

\subsection{Proof of Theorem~\ref{thm:cantorae}}

Restricting the digits to $0$ and $2$ requires a different notion of obedient position and
different constants, which is why Condition (L1') has $75$ in place of $30$.
The proof of Theorem~\ref{thm:cantorae} follows that of Theorem~\ref{thm:normal}. 
Since the digits are $0$ and $2$,
for every  integer  $t$,
\begin{equation}\label{eq:cantorfourier}
\Bigl| \int \rme^{2 \pi \rmi t x} \, d\gamma(x) \Bigr|
=  \prod_{k \in S} \frac12 \bigl| 1 +  \rme^{4 \pi \rmi t / 3^k} \bigr|
=   \prod_{k \in S} \bigl| \cos ( 2 \pi t / 3^k ) \bigr| .
\end{equation}
A factor of this product is equal to $1$ when the fractional part of $t/3^k$ is $0$ or $1/2$,
and the expansion of $1/2$ in base $3$ is $0.111\ldots$

In this subsection we redefine obedient positions.
Let $x \ge 0$ be an integer with representation $x = \sum_{k \ge 1} c_k 3^{k-1}$,
$0 \le c_k \le 2$, in base $3$.
A position $k \ge 2$ is \emph{obedient} for $x$ if $c_k \ne c_{k-1}$, and then
\begin{equation}\label{eq:cantorobedient}
\bigl| \cos ( 2 \pi x / 3^k ) \bigr| \le \cos ( \pi / 9 ) .
\end{equation}
Indeed, the fractional part $y$ of $x / 3^k$ satisfies $j/9 \le y < (j+1)/9$ with
$j = 3 c_k + c_{k-1}$ different from $0$, $4$ and $8$, so the distance $\delta$ from $y$ to the
nearest of $0$, $1/2$ and $1$ is at least $1/18$, and
$|\cos(2 \pi y)| = \cos(2 \pi \delta) \le \cos(\pi/9)$.

For integers $x \ge 0$ and $a \ge 0$, let $z_a(x)$
 be the number of $k$ in $S$ with $k \ge \max\{a, 2\}$ that are obedient for~$x$.
By~\eqref{eq:cantorfourier} and~\eqref{eq:cantorobedient}, 
for all integers $x \ge 0$ and $a \ge 0$,
\begin{equation}\label{eq:cantorproduct}
\prod_{k \in S} \bigl| \cos ( 2 \pi x / 3^k ) \bigr| \le \cos ( \pi / 9 )^{z_a(x)} .
\end{equation}
In the rest of this subsection, $r \ge 2$ is an integer
 not divisible by $3$ and $\lambda = \nu_3(r^2 - 1)$.
We use the notation of Subsection~\ref{Arbbase} with $b = 3$.
There $p_1 = 3$, $e_1 = 1$, $f_1 = 0$, $\mu = 0$, 
$b_0 = 3$, $b_1 = 1$ and $\rho = r$.
For a positive integer $\ell$ we have $\ell' = \ell / 3^{\nu_3(\ell)}$
 and, since $3$ does not divide $r$,
$$
a_n = \nu_3(\ell) \quad\text{and}\quad u_n = \ell' r^n \qquad\text{for every } n \ge 0 .
$$
The number $\Delta$ of Lemma~\ref{lem:residue} 
is $3^{\lambda}$, whatever $\ell$ is, and that lemma
says that, for every $q \ge 1$, every residue class modulo $3^q$
 contains at most $3^\lambda$ of the numbers
$u_n$, $0 \le n < 3^q$.

\begin{lemma}\label{lem:cantorcount}
Let $S$ satisfy (L1'), let $\ell$ be a positive integer and
 let $q \ge 3$ be an integer such that
the inequality in (L1') holds for $q$ and 
$\nu_3(\ell) \le 15 \log q$. Then, with $a = \nu_3(\ell)$,
$$
{\rm Card} \{ n : 0 \le n < 3^q,\ z_a(\ell r^n) < 16.2 \log q \} \le 3^{\lambda} \, 3^q q^{-3} .
$$
\end{lemma}

\begin{proof}
By (L1'), $P_q(a)$ has at least $75 \log q$ elements.
List the elements of $P_q(a) \setminus \{1\}$ in increasing order and keep the first, the third,
the fifth, \ldots of them; call them $w_1 < w_2 < \cdots < w_T$.
Then $w_{i+1} \ge w_i + 2$, so the pairs of positions $\{ w_i, w_i - 1 \}$ are pairwise disjoint, and,
since $\log q \ge 1$,
$$
T \ge \frac{75 \log q - 1}{2} \ge 37 \log q .
$$
Call an integer $x$ with $0 \le x < 3^q$ \emph{bad} if fewer than $16.2 \log q$ of the positions
$w_1, \ldots, w_T$ are obedient for $x$.

Let $x$ be uniformly distributed among the 
integers in $[0, 3^q)$ and let $d_1, \ldots, d_q$ be its digits
in base $3$, so $x = d_1 + d_2 3 + \cdots + d_q 3^{q-1}$.
The digits $d_1, \ldots, d_q$ are independent and uniformly distributed on $\{0, 1, 2\}$.
For $1 \le i \le T$, let $\zeta_i = 1$ if the position $w_i$ is not 
obedient for $x$, that is, if
$d_{w_i} = d_{w_i - 1}$, and $\zeta_i = 0$ otherwise.
Then $\zeta_i$ is a function of $d_1, \ldots, d_{w_i}$ and
$\Prob[\zeta_i = 1 \mid d_1, \ldots, d_{w_i - 1}] = 1/3$. 
An integer $x$ is \emph{bad}  if fewer than 
$16.2 \log q $ of the positions $w_1, \ldots,  w_T$   
are obedient for  $x$. 
By Lemma~\ref{lem:hoeffding} with $p = 1/3$ and $z = 16.2 \log q$,
$$
\Prob[\text{$x$ is bad}]
\le \Prob[\zeta_1 + \cdots + \zeta_T \ge T - 16.2 \log q]
\le \exp\Bigl( - \frac{2 (2T/3 - 16.2 \log q)^2}{T} \Bigr) .
$$
The exponent is increasing in $T$ for $T \ge 24.3 \log q$, so we may put $T = 37 \log q$.
For this value of $T$ the exponent is $- 2 \, (74/3 - 16.2)^2 (\log q) / 37$, which is less than
$- 3 \log q$. So the probability is at most $q^{-3}$.
So at most $3^q q^{-3}$ integers are bad.

Now let $0 \le n < 3^q$ and let $x_n$ be the residue 
of $u_n$ modulo $3^q$ with $0 \le x_n < 3^q$.
Since $\ell r^n = 3^{a} u_n$, the digit of $\ell r^n$ 
in position $i$ is $0$ for $i \le a$ and is the
digit of $u_n$ in position $i - a$ for $i > a$; 
for $i - a \le q$ the latter is the digit of $x_n$
in position $i - a$.
Hence, for $i$ in $S$ with $a + 2 \le i \le a + q$, the position
 $i$ is obedient for $\ell r^n$ if and
only if the position $i - a$ is obedient for $x_n$; and $i - a$ belongs to $P_q(a)$.
Therefore $z_a(\ell r^n)$ is at least the number of positions among $w_1, 
\ldots, w_T$ that are obedient for $x_n$,
and if $z_a(\ell r^n) < 16.2 \log q$ then $x_n$ is bad.
Each residue class modulo $3^q$ contains at most
 $3^\lambda$ of the numbers $u_n$, $0 \le n < 3^q$.
The lemma follows.
\end{proof}

\begin{lemma}\label{lem:cantorcombined}
Let $S$ satisfy (L1'),  let $\ell$ be a positive integer
 and let $N \ge 2$ be an integer such that
$q = \lfloor \log_3 N \rfloor +  1$ satisfies the 
hypotheses of Lemma~\ref{lem:cantorcount}. Then
$$
\sum_{n=0}^{N-1} \ \prod_{k \in S} \bigl| \cos ( 2 \pi \ell r^n / 3^k ) \bigr|
\le 6 \cdot 3^{\lambda} \frac{N}{(\log_3 N)^{1.005}} .
$$
\end{lemma}

\begin{proof}
Since $N < 3^q$ and all the  terms are non-negative,
 the sum is at most the same sum over $0 \le n < 3^q$.
By Lemma~\ref{lem:cantorcount}, at most 
$3^\lambda 3^q q^{-3}$ integers $n$ with $0 \le n < 3^q$ have
$z_a(\ell r^n) < 16.2 \log q$, where $a = \nu_3(\ell)$; for these we bound the product by $1$.
For the others, by~\eqref{eq:cantorproduct},
$$
\prod_{k \in S} \bigl| \cos ( 2 \pi \ell r^n / 3^k ) \bigr| \le \cos(\pi/9)^{16.2 \log q}
= q^{16.2 \log \cos (\pi/9)} \le q^{-1.005} ,
$$
because $\log \cos(\pi/9) < -0.0622$.
Therefore the sum is at most 
$3^\lambda 3^q q^{-3} + 3^q q^{-1.005} \le 2 \cdot 3^\lambda \, 3^q q^{-1.005}$,
and the lemma follows from $3^q \le 3 N$ and $q > \log_3 N$.
\end{proof}

The constants $75$ and $16.2$ play the role 
of the constants $30$ and $2.9$ of the previous sections.
They are larger because the bound $\cos(\pi/9)$ 
in~\eqref{eq:cantorobedient} is closer to $1$ than the
bound $2^{-1/2}$ in~\eqref{eq:obedient}.

\begin{lemma}\label{lem:cantorL2}
Let $S$ satisfy (L1') and let $m$ be a non-zero integer. 
For every sufficiently large integer $N$, depending on $S$, $r$ and $m$,
$$
\int \Bigl| \frac1N \sum_{n=1}^{N} \rme^{2 \pi \rmi m r^n x} \Bigr|^2 d\gamma(x)
\le \frac{1}{(\log N)^{1.001}} .
$$
\end{lemma}

\begin{proof}
As in the proof of Lemma~\ref{lem:L2}, 
with~\eqref{eq:cantorfourier} in place of~\eqref{eq:fourier},
and with $\ell_g = |m| (r^g - 1)$,
\begin{equation}\label{eq:cantordouble}
\int \Bigl| \sum_{n=1}^{N} \rme^{2 \pi \rmi m r^n x} \Bigr|^2 d\gamma(x)
\le N + 2 \sum_{g=1}^{N-1} \sum_{n=0}^{N-1} \
    \prod_{k \in S} \bigl| \cos ( 2 \pi \ell_g r^n / 3^k ) \bigr| .
\end{equation}
By Lemma~\ref{lem:lte} with $p = 3$ and $x = r$, for every $g \ge 1$,
$$
\nu_3(\ell_g) \le \nu_3(m) + \lambda + \nu_3(g) .
$$
Let $q = \lfloor \log_3 N \rfloor + 1$.
We consider separately the integers $g$ with $1 \le g \le N - 1$ 
for which $3^{\nu_3(g)}$ is at most
$(\log N)^2$ and those for which it is larger.

For the integers $g$ with $3^{\nu_3(g)} \le (\log N)^2$    we have
 $\nu_3(g) \le 2 \log_3 \log N$.
Since $N < 3^q$, we have $\log_3 \log N < \log_3 q + 1$, and $2 \log_3 q < 1.9 \log q$. Hence
$$
\nu_3(\ell_g) \le \nu_3(m) + \lambda + 2 + 1.9 \log q \le 15 \log q
$$
for every   sufficiently large $N$, depending on $r$ and $m$.
So, for $N$ large, the hypotheses of Lemma~\ref{lem:cantorcombined} hold for $\ell = \ell_g$, and
$$
\sum_{n=0}^{N-1} \ \prod_{k \in S} \bigl| \cos ( 2 \pi \ell_g r^n / 3^k ) \bigr|
\le 6 \cdot 3^{\lambda} \, (\log 3)^{1.005} \frac{N}{(\log N)^{1.005}} .
$$
There are at most $N$ such integers $g$.

For  the integers $g$ with $3^{\nu_3(g)} > (\log N)^2$, we bound each product by $1$, so each inner sum
in~\eqref{eq:cantordouble} is at most $N$.
  Each such  $g$ is a multiple of the least power of $3$ that is larger than $(\log N)^2$,
so there are at most $N / (\log N)^2$ of them.

Putting the two cases in~\eqref{eq:cantordouble} and dividing by $N^2$,
$$
\int \Bigl| \frac1N \sum_{n=1}^{N} \rme^{2 \pi \rmi m r^n x} \Bigr|^2 d\gamma(x)
\le \frac1N + \frac{12 \cdot 3^{\lambda} \, (\log 3)^{1.005}}{(\log N)^{1.005}} + \frac{2}{(\log N)^2} ,
$$
and the  right side is at most  $(\log N)^{-1.001}$ for every sufficiently large $N$.
\end{proof}

\begin{proof}[Proof of Theorem~\ref{thm:cantorae}]
The set ${\mathcal K}(S)$ is contained in ${\mathcal C}(3, S)$.
By Proposition~\ref{prop:notnormal} with $b = 3$,
 no number in ${\mathcal K}(S)$ is normal to a base
divisible by $3$, and by Lemma~\ref{lem:cut}  
every irrational number in ${\mathcal K}(S)$ is a Liouville number.
A number that is normal to  some base is irrational.
So it remains to prove that $\gamma$-almost every 
number in ${\mathcal K}(S)$ is normal to every
integer base $r \ge 2$ not divisible by $3$.

Fix such an $r$. By Lemma~\ref{lem:cantorL2}, for every non-zero integer $m$,
$$
\sum_{N \ge 1} \frac1N \int \Bigl| \frac{1}{N} \sum_{n=1}^{N} \rme^{2 \pi \rmi m r^n x} \Bigr|^2 d\gamma(x) < \infty .
$$
As in the proof of Theorem~\ref{thm:normal}, 
the theorem of Davenport, Erd\H{o}s and
LeVeque~\cite{DaErLe63} in the form 
of~\cite[Lemma~1.8]{BuLiv2} shows that, for $\gamma$-almost every $\xi$,
the sequence $(r^n \xi)_{n \ge 1}$ is 
uniformly distributed modulo one, that is, $\xi$ is normal to base $r$.
There are countably  many integers $r$, 
so $\gamma$-almost every number  in ${\mathcal K}(S)$ is normal to every
integer base $r \ge 2$ not divisible by $3$.
\end{proof}

\subsection{Proof of Corollary~\ref{cor:cantor}}

It remains to exhibit a set that satisfies (L1') and (L2).

\begin{lemma}\label{lem:Lexample}
Let $m_1 = 2^{10}$ and $m_{j+1} = m_j^2$ for $j \ge 1$. The set
$$
S = \bigcup_{j \ge 1} \{ m_j, m_j + 1, \ldots, 2 m_j \}
$$
satisfies (L1), (L1') and (L2).
\end{lemma}

\begin{proof}
For (L2), given $u \ge 1$ take $j$ with $m_j > 2 (u + 1)$ and $t = 2 m_j$: 
the least
element of $S$ larger than $t$ is $m_j^2$, and 
$(u + 1) t = 2 (u + 1) m_j < m_j^2$, so $P_q(a)$ is empty for $a = t$ and $q = u t$.

Condition (L1') implies (L1). For (L1'), let $q \ge 2 m_2$ and let $j \ge 2$
 be such that
$2 m_j \le q < 2 m_{j+1}$. Then $S \cap [1, q]$ has at least $m_j$ elements and
$$
90 \log q < 90 \log (2 m_j^2) \le m_j ,
$$
because $m_j \ge 2^{20}$ and $x \ge 90 \log (2 x^2)$ for every real number $x \ge 2^{11}$.
For every integer $a$ with $0 \le a \le 15 \log q$, the set $P_q(a)$ contains $k - a$ for
each $k \in S$ with $a < k \le q$, so it has at least $90 \log q - 15 \log q 
= 75 \log q$ elements.
\end{proof}

\begin{proof}[Proof of Corollary~\ref{cor:cantor}]
Let $S$ be the set of Lemma~\ref{lem:Lexample}. 
By Theorem~\ref{thm:cantorae}, $\gamma$-almost every
number in ${\mathcal K}(S)$ is a Liouville number
 that is normal to every integer base $r \ge 2$ not
divisible by $3$ and is not normal to any integer base divisible by $3$.
All these numbers are in the middle-third Cantor set.
Since $S$ is infinite, every point has $\gamma$-measure zero, 
and a set of full $\gamma$-measure is uncountable.
\end{proof}

\bigskip

\noindent  {\bf Statement on AI Use. }
The authors used Claude (Anthropic; model Opus 5.5) and DeepSeek (DeepSeek AI; free version, model DeepSeek-V3) 
to improve the writing of the text, to check proofs, and to make minor adjustments to them. 
These tools were not used to generate ideas or results. The authors reviewed all AI-assisted changes and take full responsibility for the content of this work.


\begin{thebibliography}{99}

\bibitem{Akh02}
R. K. Akhunzhanov, 
{\it On nonnormal numbers}, 
Mat. Zametki   72 (2002),  150--152 
(in Russian). English translation in  Math. Notes 72 (2002), 135--137.

\bibitem{Akh04}
R. K. Akhunzhanov, 
{\it On the distribution modulo 1 of exponential sequences},
Mat. Zametki  76  (2004), 163--171 (in Russian). English 
translation in  Math. Notes  76  (2004),  153--160.




\bibitem{BeBuSl16}
V. Becher, Y. Bugeaud, and T. A. Slaman, 
{\it On simply normal numbers to different bases}, 
Math. Ann. 364 (2016), 125--150.



\bibitem{BeLew26}
V. Becher and S. Lew Deveali,
{\it Normal numbers in sparse Cantor sets}. 
Preprint (2026). arXiv2607.06773. 

\bibitem{Bu02}
Y. Bugeaud,
{\it Nombres de Liouville et nombres normaux},
C. R. Acad. Sci. Paris  335 (2002), 117--120.

\bibitem{Bu12}
Y. Bugeaud,
{\it On the expansions of a real number to several integer bases}, 
Rev. Mat. Iberoam. 28 (2012), 931--946. 

\bibitem{BuLiv2}
Y. Bugeaud,
Distribution modulo one and Diophantine approximation.
Cambridge Tracts in Mathematics, Vol. 193  (2012)  Cambridge University Press, Cambridge.


\bibitem{Cas59} 
J. W. S. Cassels, 
{\it On a problem of Steinhaus about normal numbers},
Colloq. Math.  7  (1959), 95--101.

\bibitem{DaErLe63}
H. Davenport, P. Erd\H{o}s and W. J. LeVeque,
{\it On Weyl's criterion for uniform distribution},
Michigan Math. J. 10 (1963), 311--314.


\bibitem{Fur67}
H. Furstenberg,
{\it Disjointness in ergodic theory, minimal sets, and a problem
in Diophantine approximation},
Math. Systems Theory 1 (1967), 1--49.



\bibitem{Fur70}
H. Furstenberg,
{\it Intersections of Cantor sets and transversality of semigroups}.  
In: Problems in analysis (Sympos. Salomon Bochner, 
Princeton Univ., Princeton, N.J., 1969),  pp. 41--59. 
Princeton Univ. Press, Princeton, N.J., 1970. 




\bibitem{Ho26}
M. Hochman,
{\it Dense times-$b$ orbits from times-$a$ invariant sets and measures, in zero entropy}.
Preprint (2026). arXiv2609.21481. 


\bibitem{Hoe63} 
W. Hoeffding,
{\it Probability inequalities for sums of bounded random variables},
J. Amer. Statist. Assoc. 58 (1963), 13--30.


\bibitem{MaMo12}
Ch. Mauduit and C. G. Moreira,
{\it Generalized Hausdorff dimensions of sets of real numbers
with zero entropy expansion},
Ergodic Theory and Dynamical Systems 32:3 (2012), 1073--1089. 


\bibitem{MoHe38}
M. Morse and G. A. Hedlund,
{\it Symbolic dynamics},
Amer. J. Math. 60 (1938), 815--866.
   

\bibitem{MoHe40}
M. Morse and G. A. Hedlund,
{\it Symbolic dynamics II},
Amer. J. Math. 62 (1940), 1--42.


\bibitem{Schm60}
W. M. Schmidt, 
{\it On normal numbers}, 
Pacific J. Math.  10  (1960), 661--672.

\bibitem{Schm62}
W. M. Schmidt, 
{\it \"Uber die Normalit\"at von Zahlen zu verschiedenen Basen}, 
Acta Arith.  7  (1961/1962), 299--309.

\bibitem{Stei58}
H. Steinhaus,
Problem 144, The new Scottish book,
Wroc\l{}aw 1946--1958. 

\end{thebibliography}
\end{document}